\documentclass[11pt]{amsart}
\usepackage[a4paper,margin=28mm]{geometry}
\usepackage{amsmath,amssymb,mathtools}
\usepackage[T2A,T1]{fontenc}
\usepackage{lmodern}
\usepackage{microtype}
\usepackage{enumitem}
\usepackage[hidelinks,pdfusetitle]{hyperref}
\setlist{nosep}
\newcommand{\Spec}{\operatorname{Spec}}
\newcommand{\MaxSpec}{\operatorname{MaxSpec}}
\newcommand{\MinSpec}{\operatorname{MinSpec}}
\newcommand{\ann}{\operatorname{ann}}
\newcommand{\rk}{\operatorname{rk}}
\newcommand{\Supp}{\operatorname{Supp}}
\newcommand{\Ass}{\operatorname{Ass}}
\newcommand{\Frac}{\operatorname{Frac}}
\newcommand{\length}{\operatorname{length}}
\newcommand{\musp}[2][]{\mu^{*}\IfBlankTF{#1}{}{_{#1}}(#2)}
\newcommand{\muloc}[2][]{\mu_{\IfBlankTF{#1}{*}{*,#1}}(#2)}

\newtheorem{lemma}{Lemma}[section]
\newtheorem{proposition}[lemma]{Proposition}
\newtheorem{theorem}[lemma]{Theorem}
\newtheorem{corollary}[lemma]{Corollary}
\theoremstyle{remark}
\newtheorem{remark}[lemma]{Remark}
\newtheorem{example}[lemma]{Example}

\title[Local--global properties of the Dilworth number]{Local--global properties of the Dilworth number}
\newcommand{\authoremail}{d.a.kudryakov@gmail.com}
\DeclareRobustCommand{\emailauthor}[1]{\href{mailto:\authoremail}{#1}}
\author[D.~Kudryakov]{D.~\texorpdfstring{\emailauthor{Kudryakov}}{Kudryakov}}
\thanks{\textit{Email address.} \emailauthor{\texttt{\authoremail}}}
\date{}

\begin{document}
\begin{abstract}
The Dilworth number of an $R$-module $M$ is
$\musp[R]{M}=\sup_{N\subseteq M}\mu_R(N)$, where $\mu_R(N)$ is the minimal
number of generators of $N$. We compare it with the local Dilworth number
$\muloc[R]{M}\coloneq\sup_{\mathfrak m\in\MaxSpec R}\musp[R_{\mathfrak m}]{M_{\mathfrak m}}$.
We prove that, for a finitely generated $R$-module $M\neq0$ with
connected Noetherian $A=R/\ann_R(M)$, the inequality
$\musp[R]{M}>\muloc[R]{M}$ holds precisely when $A$ is a nonfactorial
Dedekind domain and $M$ is projective over $A$, in which case
$\muloc[R]{M}=\rk_A(M)$ and $\musp[R]{M}=\rk_A(M)+1$. We extend this criterion
to disconnected Noetherian $A$ and characterize the Noetherian
rings over which the two numbers agree for all finitely generated modules.
We apply these results to bound minimal numbers of relations and
compute both Dilworth numbers for finitely generated modules over
Dedekind domains. We also study when localization at finitely many
maximal ideals suffices to compute $\muloc[R]{M}$.
\end{abstract}
\maketitle

\section{Introduction}\label{sec:introduction}

For a module $N$ over a commutative ring $R$, write $\mu_R(N)$ for its
minimal number of generators. The \emph{Dilworth
number} of an $R$-module $M$ is $\musp[R]{M}\coloneq\sup_{N\subseteq M}\mu_R(N)$,
where $N$ ranges over the submodules of $M$.
For $\mathfrak p\in\Spec R$, put
$\mu_{\mathfrak p}(M)\coloneq\mu_{R_{\mathfrak p}}(M_{\mathfrak p})$ and
$\musp[\mathfrak p]{M}\coloneq\musp[R_{\mathfrak p}]{M_{\mathfrak p}}$.
We call $\muloc[R]{M}\coloneq\sup_{\mathfrak m\in\MaxSpec R}\musp[\mathfrak m]{M}$
the \emph{local Dilworth number} of $M$.
Watanabe \cite[2.1]{Watanabe1987} introduced the term \emph{Dilworth number}
for Artinian local rings. Matsumura \cite[\S~3, p.~159]{Matsumura1990}
extended this definition to finitely generated modules of dimension at most one over
a Noetherian local ring.
In Gilmer's terminology, an $R$-module $M$ \emph{has rank $k$} if
$\musp[R]{M}\le k$ for a positive integer $k$ \cite[p.~381]{Gilmer1972}.
Clark \cite[\S~1]{Clark2018} calls $\musp[R]{R}$ the \emph{rank of the ring}
$R$. Kudryakov \cite[Introduction]{Kudryakov2026} wrote $\operatorname{lrk}R$
for $\muloc[R]{R}$ and said that $R$ is \emph{of local rank} if
$\musp[R]{R}=\muloc[R]{R}$.
Zanardo's \emph{Mal'cev rank} \cite[\S~2]{Zanardo2015} and Bovdi and
Kurdachenko's \emph{special rank} \cite[\S~1]{BovdiKurdachenko2021}
both coincide with the Dilworth number for Noetherian modules.
Kirby, Sally, Ikeda, Sekiguchi, Gunston and Asgharzadeh also studied
Dilworth numbers over local rings
\cite{Sekiguchi1996,IkedaWatanabe2009,Asgharzadeh,Gunston1998,Ikeda1996,Ikeda1997,Sally1978,Kirby1975}.
Ameziane Hassani, Kabbaj, Okon, Rush and Vicknair studied Dilworth
numbers of group rings \cite{HassaniEtAl2000,OkonVicknair2000,OkonRushVicknair2000}.

Localization gives $\muloc[R]{M}\le\musp[R]{M}$
(Remark~\ref{prop:special-rank-basic}\ref{prop:local-below-global}).
For a finitely generated module $M$ over a Noetherian ring $R$ with
$\dim R\le1$, the Forster--Swan bound (\cite[Satz~1]{Forster1964} and
\cite[Theorem~2]{Swan1967}) gives $\musp[R]{M}\le\muloc[R]{M}+1$
(Corollary~\ref{lem:one-dimensional-generator-bound}).
Cohen \cite[Theorem~10]{Cohen1950} originally proved this bound for
$M=R$ when $R$ is a Noetherian domain with $\muloc[R]{R}<\aleph_0$.
For a nonfactorial Dedekind domain $D$,
$\musp[D]{D}=2$ and $\muloc[D]{D}=1$.
\phantomsection\label{intro:clark-locality}Clark \cite[2.6]{Clark2018}
proved that for every one-dimensional nonnormal Noetherian domain $R$,
$\musp[R]{R}=\muloc[R]{R}=\sup_{\mathfrak m\in\MaxSpec R}e_{\mathfrak mR_{\mathfrak m}}(R_{\mathfrak m})$,
where $e$ denotes Hilbert--Samuel multiplicity.
The following theorem classifies the Noetherian rings with
$\musp[R]{R}\ne\muloc[R]{R}$.

\begin{theorem}[{\cite[1.2]{Kudryakov2026}}]
\label{prop:ring-classification-literature}
For a Noetherian ring $R$, the following conditions are equivalent:
\begin{enumerate}[label=\textup{(\roman*)}]
\item\label{intro:ring-gap} $\musp{R}\ne\muloc{R}$\textup{;}
\item\label{intro:ring-list} $R\cong A_1\times\cdots\times A_k\times D_1\times\cdots\times D_m$,
where $k\ge0$, $m\ge1$, the $A_i$ are local Artinian principal ideal
rings, the $D_j$ are Dedekind domains, and at least one $D_j$ is nonfactorial.
\end{enumerate}
\end{theorem}

These results motivate the question of which finitely generated
$R$-modules $M$ satisfy $\musp[R]{M}\ne\muloc[R]{M}$.
Our main result is the following.

\begin{theorem}\label{thm:connected}
Let $M\ne0$ be a finitely generated $R$-module such that $A\coloneq R/\ann_R(M)$ is Noetherian and connected. The following conditions
are equivalent.
\begin{enumerate}[label=\textup{(\roman*)}]
\item\label{thm:connected-gap} $\musp[R]{M}\ne\muloc[R]{M}$\textup{;}
\item\label{thm:connected-dedekind} $A$ is a nonfactorial Dedekind
domain and $M$ is projective over $A$.
\end{enumerate}
When they hold, $\muloc[R]{M}=\rk_A(M)$ and $\musp[R]{M}=\rk_A(M)+1$.
\end{theorem}

We prove Theorem~\ref{thm:connected} in Section~\ref{sec:main-proof}.
Proposition~\ref{prop:artinian-modules} gives
$\musp[R]{M}=\muloc[R]{M}<\aleph_0$ for every finitely generated
module $M$ over an Artinian ring $R$, directly generalizing the case
$M=R$ of \cite[1.9]{Kudryakov2026}.
Passage to $A\coloneq R/\ann_R(M)$ gives
$\musp[R]{M}=\musp[A]{M}$ and $\muloc[R]{M}=\muloc[A]{M}$
(Lemma~\ref{lem:ann}). Lemma~\ref{lem:add} proves
$\musp[R]{M\oplus N}=\musp[R]{M}+\musp[R]{N}$ if $R$ is local
or $\max\{\musp[R]{M},\musp[R]{N}\}\ge\aleph_0$.
For $n\ge0$, it also gives $\muloc[R]{R^n}=n\muloc[R]{R}$ and shows that
$\musp[R]{R^n}=\muloc[R]{R^n}$ whenever $\musp[R]{R}=\muloc[R]{R}$.
Corollary~\ref{prop:generator-bound} establishes
$\musp[R]{M}\le\mu_R(M)\musp[R]{R}$ for finitely generated modules,
extending Gilmer's bound \cite[Proposition~2]{Gilmer1972} to rings
with $\musp[R]{R}\ge\aleph_0$. In Remark~\ref{prop:local-special-rank-bounds}
we obtain the analogous bound for the local Dilworth number.
For a finitely generated faithful $R$-module $M$,
Proposition~\ref{prop:finite-special-ranks} shows that
$\musp[R]{M}<\aleph_0$, $\musp[R]{R}<\aleph_0$,
$\muloc[R]{M}<\aleph_0$, and $\muloc[R]{R}<\aleph_0$ are equivalent for
Noetherian $R$.
For a finitely generated torsion-free module $M$ of rank $r$ over
$R\ne0$, Lemma~\ref{lem:lattice-embeddings} gives
$\musp[R]{M}=\musp[R]{R^r}$ and $\muloc[R]{M}=r\muloc[R]{R}$.

For a finitely generated $R$-module $M$ with $A=R/\ann_R(M)$ Noetherian,
we call a minimal prime $\mathfrak p$ of $A$ \emph{critical} if
$\dim A/\mathfrak p=1$ and $\musp[\mathfrak q]{M}=\muloc[A]{M}$
for every $\mathfrak q\in\Spec A$ containing $\mathfrak p$.
When $\musp[R]{M}>\muloc[R]{M}$, Lemmas~\ref{lem:critical} and \ref{lem:dvr}
identify and analyze such a prime. The corresponding steps for rings
appear in \cite[2.2]{Kudryakov2026}.
For a finitely generated module $M$ over a Noetherian ring $R$ with
$\dim R\le1$, Proposition~\ref{prop:component-computation} uses Ikeda's
formula (Proposition~\ref{prop:ikeda-computation}) and the associativity
formula for multiplicity to compute $\musp[\mathfrak m]{M}$ from zeroth
local cohomology, the local Dilworth numbers of the one-dimensional
quotients by minimal primes, and the lengths of $M$ at those primes.
For a finitely generated module $X$ over a Noetherian local ring
$(B,\mathfrak m)$,
Remark~\ref{rem:local-consequences}\ref{lem:local-computation} shows that $L\subseteq X$ with $\dim(X/L)=1$ satisfies $\mu_B(L)<\musp[B]{X}$,
extending the height-zero ideal case of \cite[2.1]{Kudryakov2026}.
Remark~\ref{rem:local-consequences}\ref{lem:rigidity} shows that if
$\mu_{\mathfrak q}(X)=\musp[B]{X}$ at a nonmaximal
prime $\mathfrak q$, then $\mu_B(\mathfrak m^nX)=\musp[B]{X}$ for $n\ge0$
and it suffices to check the injectivity of a $B$-linear map from $X$
at $\mathfrak q$ alone.

Section~\ref{sec:arbitrary} contains generalizations of Theorem~\ref{thm:connected}
and module-theoretic consequences.
By applying Theorem~\ref{thm:connected} on each connected component,
Corollary~\ref{cor:all} extends it to finitely generated $R$-modules $M\ne0$
for which $R/\ann_R(M)$ is Noetherian.
Under these hypotheses, Corollary~\ref{cor:ambient} characterizes
$\musp[R]{M}>\muloc[R]{M}$ by the existence of a prime
$\mathfrak p\supseteq\ann_R(M)$ for which $R/\mathfrak p$ is a nonfactorial
Dedekind domain and $M/\mathfrak pM$ is projective of sufficiently
large rank over $R/\mathfrak p$. In this case we also have $\musp[R]{M}=\muloc[R]{M}+1$.
For Noetherian $R$, Corollary~\ref{cor:ambient-cases} gives criteria
for $\musp[R]{M}>\muloc[R]{M}$ when $\ann_R(M)$ is nilpotent, when $M$
is projective, and
when $M$ is torsion-free over a domain.
Corollary~\ref{prop:all-modules-equal-ranks} characterizes the Noetherian
rings for which $\musp[R]{M}=\muloc[R]{M}$ for every finitely generated
$R$-module $M$. The polynomial ring $R=A[t]$ with $A$ Artinian is
an example (Example~\ref{ex:artinian-polynomial}). This generalizes
the case $M=R$ of \cite[3.3]{Kudryakov2026}.

In Section~\ref{sec:applications} we study the number of relations in
a presentation. For any two epimorphisms
$\varphi,\psi\colon R^n\twoheadrightarrow M$ over a Dedekind domain $R$,
Levy \cite[1.9]{Levy1966} shows that an automorphism of $R^n$ carries
$\ker\varphi$ onto $\ker\psi$, so $\mu_R(\ker\varphi)=\mu_R(\ker\psi)$.
In Proposition~\ref{prop:relations-fixed} we extend this equality to
all Noetherian rings $R$ with $\dim R\le1$.
Example~\ref{ex:kaplansky-relations} shows that these numbers can differ
when $\dim R=2$.
The proof of Proposition~\ref{prop:relations-fixed} uses
Lemma~\ref{lem:free-summand-generators}, which characterizes nonzero
Hermite rings (rings over which every finitely generated stably free
module is free \cite[I.4.1, I.4.6]{Lam2006}) by the equality
$\mu_R(M\oplus R^q)=\mu_R(M)+q$ for all finitely generated $R$-modules
$M$ and all integers $q\ge0$.

For any ring $R$, a finitely generated $R$-module $M$ and an integer
$n\ge\mu_R(M)$, put
\[
  \rho_n(M)\coloneq\rho_{n,R}(M)\coloneq
  \min_{\varphi\colon R^n\twoheadrightarrow M}\mu_R(\ker\varphi),\qquad
  \rho(M)\coloneq\rho_{\mu_R(M)}(M).
\]
For finitely presented $M$, $\rho(M)=\operatorname{rel}(M)$ in the notation of
\cite[\S~3]{Mehdi2013} and, for local $R$, \cite[\S~3]{AlKawaritCouchot2011}.
For any ring $R$ and $n\ge1$, put
$\operatorname{rel}_n(R)\coloneq
\sup_{\varphi\colon R^n\twoheadrightarrow M}\mu_R(\ker\varphi)$,
where both $M$ and $\varphi$ vary.
For $n,m\ge1$, the modules used to test $(n,m)$-purity by tensoring
are precisely those $M$ with $\mu_R(M)\le n$ and $\rho_n(M)\le m$
(\cite[1.1, 1.3]{ZhuChenZhang2003} and \cite[Introduction]{AlKawaritCouchot2011}).
Al-Kawarit and Couchot
\cite[3.5]{AlKawaritCouchot2011} compare these purities using the supremum
of $\mu_{R_{\mathfrak m}}(I)$ over $\mathfrak m\in\MaxSpec R$ and finitely
generated ideals $I\subseteq R_{\mathfrak m}$.
For Noetherian $R$, this supremum is $\muloc[R]{R}$, and the test class
contains every module generated by $n$ elements exactly when
$m\ge\operatorname{rel}_n(R)$, since
Corollary~\ref{cor:relations-optimal} gives
\[
  \operatorname{rel}_n(R)=\sup_{\mu_R(M)\le n}\rho_n(M)=\musp[R]{R^n}=
  \begin{cases}
    n+1,&\text{if }R\text{ is as in Theorem~\ref{prop:ring-classification-literature}\ref{intro:ring-list}},\\
    n\operatorname{rel}_1(R),&\text{otherwise.}
  \end{cases}
\]
For a finitely generated module $M$ over a Dedekind domain $D$, write
$M\cong P\oplus T$ and $T\cong\bigoplus_jD/I_j$, with $P$ projective and $T$
torsion \cite[8.8.6(b), 8.8.10]{IschebeckRao}. For $n\ge\mu_D(M)$,
Corollary~\ref{cor:relations} gives
\[
  \rho_n(M)=
  \begin{cases}
    n-\rk_D(P),&\text{if } \prod_j I_j\cong\det P,\\
    n-\rk_D(P)+1,&\text{otherwise.}
  \end{cases}
\]
For $n\ge1$ and $D$ not a field, it also gives
$\operatorname{rel}_n(D)=\max_{\mu_D(M)=n}\rho(M)$, which equals $n$
if $D$ is a PID and $n+1$ otherwise.

For a finitely generated module $M$ with $R/\ann_R(M)$ Noetherian,
Sections~\ref{sec:main-proof} and \ref{sec:arbitrary} reduce the computation
of $\musp[R]{M}$ to that of $\muloc[R]{M}$. This motivates the search
for finite sets of maximal ideals
that suffice to compute $\muloc[R]{M}$. We pursue this question in
Section~\ref{sec:computation}.
For Noetherian $R$ with $\dim R\le1$, Proposition~\ref{prop:finite-reduction}
reduces the computation of $\muloc[R]{M}$ to the local Dilworth numbers of the
one-dimensional components, weighted by the generic lengths, and
calculations at finitely many exceptional maximal ideals.
Thus, apart from these finitely many local calculations, the problem
reduces to computing the local Dilworth numbers of one-dimensional Noetherian
domains, which we study in the rest of Section~\ref{sec:computation}.
Proposition~\ref{prop:dedekind-module-ranks} computes both numbers for
every finitely generated module $M$ over a Dedekind domain $D$.
For nonnormal Noetherian domains of dimension one with finite normalization,
Pettersson's result reduces the search to the maximal ideals containing
the conductor.

\begin{proposition}[Pettersson {\cite[Theorem~15]{Pettersson1999}}]\label{prop:conductor-witness}
Let $D$ be a one-dimensional Noetherian domain with normalization
$\overline D$ and conductor
$C\coloneq(D:\overline D)=\{a\in D\mid a\overline D\subseteq D\}$.
If $D\ne\overline D$ and $C\ne0$, some maximal ideal $\mathfrak n$
containing $C$ satisfies
$\musp[D]{D}=\mu_D(C)=\mu_{\mathfrak n}(C)=\musp[\mathfrak n]{D}$.
\end{proposition}
(By \cite[2.1]{GreuelLaplagneSeelisch2010},
$C\ne0$ if and only if $\mu_D(\overline D)<\aleph_0$.)
In this case $D/C$ is Artinian, so it
suffices to search the finitely many maximal ideals containing $C$.
For $\musp[D]{D}=2$, Pettersson \cite[Lemma~6]{Pettersson1999} shows that
$\musp[\mathfrak n]{D}=2$ for every $\mathfrak n\supseteq C$ in $\MaxSpec D$. Remark~\ref{rem:rank-two-maximizers}
uses any element of $\overline D\setminus D$ to locate maximizers
even when $C=0$.
Corollary~\ref{cor:maximizing-power} shows that for a one-dimensional
Noetherian domain $D$, the number $d\coloneq\musp[D]{D}<\aleph_0$ and
a maximal ideal $\mathfrak n$ with $\musp[\mathfrak n]{D}=d$ determine
an ideal attaining $d$, namely $\mathfrak n^{d-1}$.

Subsection~\ref{subsec:orders} deals with orders.
For a nonmaximal order $D$ in a finite separable extension of the
fraction field of a one-dimensional PID, Marseglia
\cite[4.4, 4.7]{Marseglia2024} gives the following formula in terms
of the normalization $\overline D$.
\[
  \musp[D]{D}=\mu_D(\overline D)=1+\mu_D(\overline D/D)
  =\max_{\mathfrak n\in\MaxSpec D}
   \dim_{D/\mathfrak n}(\overline D/\mathfrak n\overline D).
\]
(Clearing denominators identifies the maximum over fractional ideals
in his result with $\musp[D]{D}$.)
Proposition~\ref{prop:order-discriminant-layer} computes the local
Dilworth numbers directly in the order $D$ itself.
When $\mathfrak n$ contains the discriminant, the formula gives
$\musp[\mathfrak n]{D}$ in terms of a single layer of the nilradical
of an Artinian quotient of $D$. Otherwise $\musp[\mathfrak n]{D}=1$.
Proposition~\ref{prop:quadratic-radical-orders} applies the formula to
compute $\muloc[D]{D}$ and $\musp[D]{D}$ for quadratic orders
of the form $D=\mathbb Z[\sqrt a]$, $a\in\mathbb Z$.
In an arbitrary finite extension of inseparable
degree $q$, Proposition~\ref{prop:order-inseparable-bound} gives
$\musp[\mathfrak n]{D}\le q$ outside finitely many
maximal ideals. If $\musp[D]{D}>q$, Corollary~\ref{cor:order-separable-maximizers}
shows that every maximal ideal $\mathfrak n$ satisfying
$\musp[\mathfrak n]{D}=\musp[D]{D}$ belongs to this finite set.
For the coordinate ring $D$ of an integral affine curve over a perfect
field, the Jacobian criterion reduces the computation of the local
Dilworth number $\muloc[D]{D}$ to the finitely many singular maximal
ideals (Remark~\ref{rem:orders-and-curves}\ref{rem:affine-curve-computation}).

Clark \cite[3.8]{Clark2018} realizes any finite list of integers at least
two as the multiplicities at the singular primes of a number field order.
Cohen \cite[pp.~38--40]{Cohen1950} constructed a one-dimensional
Noetherian domain $D$ with unbounded finite values
$\musp[\mathfrak n]{D}$ for $\mathfrak n\in\MaxSpec D$.
In Proposition~\ref{ex:prescribed-local-dilworth} we use Hochster's
construction \cite[Proposition~1]{Hochster1973} to realize any sequence of
integers $r_i\ge2$ as
$\musp[\mathfrak m_i]{D}=r_i$ in a one-dimensional Noetherian domain $D$.
In Proposition~\ref{ex:noncomputable-dilworth} we use this construction
to obtain a family of domains $D_T$ for which there is no algorithm
that computes $\musp[D_T]{D_T}$ from an arbitrary Turing machine $T$
or even produces a finite list of maximal ideals guaranteed to contain
some $\mathfrak m$ with
$\musp[(D_T)_{\mathfrak m}]{(D_T)_{\mathfrak m}}=\musp[D_T]{D_T}$.

\subsection*{Preliminaries}\label{sec:preliminaries}

All rings are associative and commutative with identity and all modules are unital.
We use the conventions of \cite{Matsumura} for commutative algebra and
take suprema of cardinals with $\sup\varnothing=0$
\cite[Ch.~III, \S~1, no.~9, Example~1, and \S~3, no.~2]{BourbakiSets}.

\begin{remark}\label{prop:special-rank-basic}
Let $f\colon R\to A$ be a ring homomorphism and let $M$ be an $R$-module. Then
\begin{enumerate}[label=\textup{(\roman*)},beginpenalty=10000]
\item\label{prop:special-rank-base-change}
$\mu_A(M\otimes_RA)\le\mu_R(M)$\textup{;}
\item\label{prop:special-rank-localization}
for every multiplicative system $S\subseteq R$,
$\musp[S^{-1}R]{S^{-1}M}\le\musp[R]{M}$\textup{;}
\item\label{prop:special-rank-quotient}\label{prop:special-rank-submodule}\label{prop:local-below-global}
for every submodule $N\subseteq M$,
\[
 \mu(M/N)\le\mu(M),\qquad \musp{M/N}\le\musp{M},\qquad
 \muloc{N}\le\musp{N}\le\musp{M}\textup{;}
\]
\item\label{prop:countable-special-rank}
if $M$ is Noetherian (in particular, finitely generated over a
Noetherian ring \cite[3.1(iii)]{Matsumura}), then $\musp{M}\le\aleph_0$.
\end{enumerate}
For $\musp{M}<\aleph_0$, Gilmer
\cite[Proposition~1(1)]{Gilmer1972} gives the bounds on $\musp{M/N}$ and
$\musp{N}$ in \ref{prop:special-rank-quotient}. Bovdi and Kurdachenko
\cite[Lemma~1]{BovdiKurdachenko2021} give the corresponding bounds for
special rank.

If $M=\langle X\rangle_R$, then
$M\otimes_R A=\langle x\otimes1\mid x\in X\rangle_A$.
For $\lambda\colon M\to S^{-1}M$ and $K\subseteq S^{-1}M$, we have
$K=S^{-1}\lambda^{-1}(K)$ \cite[12.12(2)(b)]{AltmanKleiman}.
Hence $\mu_{S^{-1}R}(K)\le\mu_R(\lambda^{-1}(K))\le\musp[R]{M}$.
For $N\subseteq L\subseteq M$, the projection $L\twoheadrightarrow L/N$
gives $\mu(L/N)\le\mu(L)$. Thus
\[
 \musp{M/N}=\sup_{N\subseteq L\subseteq M}\mu(L/N)\le\musp{M}.
\]
Apply \ref{prop:special-rank-localization} to $N$ at each maximal ideal
to obtain $\muloc{N}\le\musp{N}$.
\end{remark}

\begin{remark}\label{rem:special-rank-scalar-extension}
Let $D$ be a nonfactorial Dedekind domain with $\operatorname{char}D=0$
and $F\coloneq\Frac(D)$. For the trivial group, the torsion-free module
$D$ contradicts \cite[Theorem~2]{BovdiKurdachenko2021}, since its special
ranks satisfy
$\musp[D]{D}=2>1=\musp[F]{D\otimes_D F}$.
\end{remark}

Write $\Supp M\coloneq\{\mathfrak p\in\Spec R\mid M_{\mathfrak p}\ne0\}$.

\begin{theorem}[Forster--Swan]\label{prop:forster}
If $R$ is Noetherian and $M$ is a finitely generated $R$-module, then
$\mu(M)\le\sup_{\mathfrak p\in\Supp M}
\bigl(\mu_{\mathfrak p}(M)+\dim R/\mathfrak p\bigr)$.
\end{theorem}

Write $g(M)\coloneq\sup_{\mathfrak m\in\MaxSpec R}\mu_{\mathfrak m}(M)$.

\begin{corollary}\label{lem:one-dimensional-generator-bound}
Let $R$ be Noetherian with $\dim R\le1$ and let $M$ be a finitely generated $R$-module.
Then
$\mu(M)\le g(M)+1$ and $\musp{M}\le\muloc{M}+1$.
\end{corollary}
The second inequality holds for Noetherian rings of arbitrary dimension
in the case of $M=R$ \cite[1.8]{Kudryakov2026}.
\begin{proof}
Let $N\subseteq M$. For $\mathfrak p\in\Spec R$, choose a maximal
ideal $\mathfrak m\supseteq\mathfrak p$.
By Remark~\ref{prop:special-rank-basic}\ref{prop:special-rank-base-change}
applied to $R_{\mathfrak m}\to R_{\mathfrak p}$,
$\mu_{\mathfrak p}(N)\le\mu_{\mathfrak m}(N)\le g(N)$.
Thus Theorem~\ref{prop:forster} gives $\mu(N)\le g(N)+1$.
By \cite[1.3.13]{IschebeckRao},
$N_{\mathfrak m}\subseteq M_{\mathfrak m}$, so $g(N)\le\muloc{M}$.
Hence $\musp{M}=\sup_{N\subseteq M}\mu(N)\le\muloc{M}+1$.
\end{proof}

\begin{proposition}\label{prop:pid-generator-monotonicity}
If $R$ is a principal ideal ring and $M$ is a finitely generated $R$-module, then
every submodule $N\subseteq M$ satisfies $\mu(N)\le\mu(M)$.
Consequently, $\musp{M}=\mu(M)$.
\end{proposition}
\begin{proof}
Apply \cite[1.3]{WiegandWiegand1975} with $k=1$.
Here $\mu(N)<\aleph_0$ since $R$ is Noetherian.
\end{proof}

For an $R$-module $M$, write $\length_R(M)$ for its length and
$\ann_R(M)$ for its annihilator. Put $\dim M\coloneq\dim(R/\ann_R(M))$.
For a module $X$ over a Noetherian local ring $(B,\mathfrak n)$,
its zeroth local cohomology module is
$H^0_{\mathfrak n}(X)\coloneq\bigcup_{q\ge1}(0:_X\mathfrak n^q)$
\cite[3.5.2, 3.5.3(a)]{BrunsHerzog1998}.

\begin{proposition}[Ikeda {\cite[2.4]{Ikeda1997}}]\label{prop:ikeda-computation}
Let $(B,\mathfrak n)$ be a Noetherian local ring and $X$ a finitely
generated $B$-module with $\dim B=\dim X=1$.
Write $e_{\mathfrak n}(X)\coloneq\lim_{j\to\infty}\length_B(X/\mathfrak n^jX)/j$
for its Hilbert--Samuel multiplicity \cite[p.~107]{Matsumura}.
Then $\musp{X}=e_{\mathfrak n}(X)+\musp{H^0_{\mathfrak n}(X)}$.
For a domain $B$ this gives $\musp{B}=e_{\mathfrak n}(B)$.
\end{proposition}
\begin{proof}
Ikeda computes the multiplicity over
$A\coloneq B/I$, where $I\coloneq\ann_B(X)$.
Put $\overline{\mathfrak n}\coloneq\mathfrak n/I$.
For $j\ge1$, $\overline{\mathfrak n}^jX=(\mathfrak n^j+I)X=\mathfrak n^jX$ and
$\length_A(X/\overline{\mathfrak n}^jX)=\length_B(X/\mathfrak n^jX)$,
since the $A$- and $B$-submodules coincide.
As $\dim A=\dim X=\dim B=1$,
\[
 e_{\overline{\mathfrak n}}(X)
 =\lim_{j\to\infty}\frac{\length_A(X/\overline{\mathfrak n}^jX)}{j}
 =\lim_{j\to\infty}\frac{\length_B(X/\mathfrak n^jX)}{j}
 =e_{\mathfrak n}(X).
\]
Thus Ikeda's formula applies with $e_{\mathfrak n}(X)$.
For a domain $B$, $H^0_{\mathfrak n}(B)=0$.
\end{proof}

\begin{proposition}[{\cite[1.10]{Kudryakov2026}}]\label{prop:ring-dimension-bound}
If $R$ is Noetherian and $\muloc{R}<\aleph_0$, then $\dim R\le1$.
\end{proposition}

\section{The main theorem}\label{sec:main-proof}

\begin{proposition}\label{prop:artinian-modules}
For every finitely generated module $M$ over an Artinian ring $R$,
we have
$\musp{M}=\muloc{M}<\aleph_0$.
\end{proposition}
\begin{proof}
By \cite[19.8--19.9]{AltmanKleiman}, $R$ is Noetherian,
$\Spec R=\MaxSpec R$ and $\length(M)<\aleph_0$.
For each $N\subseteq M$, Theorem~\ref{prop:forster} gives
$\mu(N)\le g(N)\le\muloc{M}$. Thus
$\musp{M}=\muloc{M}\le\length(M)$, since $\mu(N)\le\length(N)$.
\end{proof}

\begin{lemma}\label{lem:ann}
Let $M$ be an $R$-module and set $A\coloneq R/\ann_R(M)$. Then
$\mu_R(M)=\mu_A(M)$, $\musp[R]{M}=\musp[A]{M}$, and $\muloc[R]{M}=\muloc[A]{M}$.
\end{lemma}
\begin{proof}
Since $\langle X\rangle_R=\langle X\rangle_A$ for every $X\subseteq M$,
we have $\mu_R(N)=\mu_A(N)$ for all $N\subseteq M$.
Put $I\coloneq\ann_R(M)$ and let $\mathfrak m\in\MaxSpec R$.
If $I\nsubseteq\mathfrak m$, then $M_{\mathfrak m}=0$.
Otherwise $M_{\mathfrak m}\cong M_{\mathfrak m/I}$ and
$A_{\mathfrak m/I}\cong R_{\mathfrak m}/IR_{\mathfrak m}$
by \cite[3.4(iii)]{AtiyahMacdonald}. The same argument gives
$\musp[\mathfrak m]{M}=\musp[\mathfrak m/I]{M}$.
\end{proof}

\begin{lemma}\label{lem:add}
$\musp{E}\le\musp{M}+\musp{N}$ for every exact sequence
$0\to M\to E\to N\to0$ of $R$-modules.
In particular, $\musp{M\oplus N}\le\musp{M}+\musp{N}$, with equality
if $R$ is local or if $\max\{\musp{M},\musp{N}\}\ge\aleph_0$.
For every integer $n\ge0$, $\muloc{R^n}=n\muloc{R}$.
If $\musp{R}=\muloc{R}$, then $\musp{R^n}=\muloc{R^n}$.
\end{lemma}

For finite Dilworth numbers, Gilmer \cite[Proposition~1(2)]{Gilmer1972}
proves the bound for extensions.
Bovdi and Kurdachenko
\cite[Lemma~2]{BovdiKurdachenko2021} prove it over a Noetherian ring
when $M$ and $N$ have finite special rank, computed using finitely
generated submodules.
For Mal'cev rank, Zanardo \cite[2.1]{Zanardo2015} proves subadditivity
in general and additivity on direct sums over a local ring.
For $\musp{R}<\aleph_0$, the inequality $\musp{R^n}\le n\musp{R}$
is a special case of Wiegand and Wiegand \cite[1.3]{WiegandWiegand1975}.
\begin{proof}
For $L\subseteq E$ with image $\overline L\subseteq N$, the exact sequence
$0\to L\cap M\to L\to\overline L\to0$ gives
\[
 \mu(L)\le\mu(L\cap M)+\mu(\overline L)\le\musp{M}+\musp{N}.
\]
If $\max\{\musp{M},\musp{N}\}\ge\aleph_0$, then
$\musp{M}+\musp{N}=\max\{\musp{M},\musp{N}\}\le\musp{M\oplus N}$.
Otherwise $\musp{M\oplus N}\le\musp{M}+\musp{N}<\aleph_0$,
so all submodules of $M\oplus N$ are finitely generated.
Thus Mal'cev rank and Dilworth number agree on $M$, $N$ and $M\oplus N$,
and Zanardo's equality \cite[2.1]{Zanardo2015} applies for local $R$.

Local additivity gives $\musp[\mathfrak m]{R^n}=n\musp[\mathfrak m]{R}$
for $\mathfrak m\in\MaxSpec R$. Taking suprema, we obtain
\[
 n\muloc{R}=\muloc{R^n}\le\musp{R^n}\le n\musp{R}.\qedhere
\]
\end{proof}

\begin{corollary}\label{prop:generator-bound}
$\musp{M}\le\mu(M)\musp{R}$ for every finitely generated
$R$-module $M$.
\end{corollary}
\begin{proof}
For $n\coloneq\mu(M)$, apply
Remark~\ref{prop:special-rank-basic}\ref{prop:special-rank-quotient}
and Lemma~\ref{lem:add} to $R^n\twoheadrightarrow M$ to obtain
$\musp{M}\le\musp{R^n}\le n\musp{R}$.
\end{proof}

\begin{remark}\label{prop:local-special-rank-bounds}
For a finitely generated $R$-module $M$ and $\mathfrak m\in\MaxSpec R$,
Corollary~\ref{prop:generator-bound} over $R_{\mathfrak m}$ gives
\[
\mu_{\mathfrak m}(M)\le\musp[\mathfrak m]{M}
\le\mu_{\mathfrak m}(M)\musp[\mathfrak m]{R}\le g(M)\muloc{R}.
\]
Thus $g(M)\le\muloc{M}\le g(M)\muloc{R}$.
\end{remark}

\begin{proposition}\label{prop:finite-special-ranks}
Let $M$ be a finitely generated $R$-module, set
$A\coloneq R/\ann_R(M)$, and write $n\coloneq\mu_R(M)$. Then
$\musp[R]{M}\le n\musp[A]{A}$ and $\musp[A]{A}\le n\musp[R]{M}$.
The following conditions are equivalent.
\begin{enumerate}[label=\textup{(\roman*)}]
\item\label{prop:finite-global-module} $\musp[R]{M}<\aleph_0$\textup{;}
\item\label{prop:finite-global-ring} $\musp[A]{A}<\aleph_0$\textup{;}
\item\label{prop:finite-local-module} $A$ is Noetherian and $\muloc[R]{M}<\aleph_0$\textup{;}
\item\label{prop:finite-local-ring} $A$ is Noetherian and $\muloc[A]{A}<\aleph_0$.
\end{enumerate}
Under these conditions $\dim A\le1$. In particular, $R/\ann_R(X)$
is Noetherian for every $R$-module $X$ with $\musp{X}<\aleph_0$.
\end{proposition}
\begin{proof}
By Lemma~\ref{lem:ann} we may work over $A$.
Write $M=\langle m_1,\ldots,m_n\rangle_A$. Since $\ann_A(M)=0$,
\[
 A^n\twoheadrightarrow M,\quad e_i\mapsto m_i,\qquad
 A\hookrightarrow M^n,\quad a\mapsto(am_1,\ldots,am_n).
\]
By Corollary~\ref{prop:generator-bound} and Lemma~\ref{lem:add},
$\musp{M}\le n\musp{A}$ and $\musp{A}\le\musp{M^n}\le n\musp{M}$.
The same maps after localization give
$\muloc{M}\le n\muloc{A}$ and $\muloc{A}\le n\muloc{M}$.
Thus \ref{prop:finite-global-module} and \ref{prop:finite-global-ring}
are equivalent, as are \ref{prop:finite-local-module} and
\ref{prop:finite-local-ring}. The equivalence of
\ref{prop:finite-global-ring} and \ref{prop:finite-local-ring}
is Gilmer's criterion \cite[Theorem~3]{Gilmer1972}.
Under \ref{prop:finite-local-ring},
Proposition~\ref{prop:ring-dimension-bound} gives $\dim A\le1$.
The last assertion follows from $\mu(X)\le\musp{X}<\aleph_0$.
\end{proof}

\begin{remark}\label{rem:finite-special-ranks}\leavevmode
\begin{enumerate}[label=\textup{(\roman*)}]
\item\label{rem:free-finiteness}
For $M\cong R^n$ with $n\ge1$, the inclusion $R\hookrightarrow M$
sharpens the second bound in Proposition~\ref{prop:finite-special-ranks}
to $\musp{R}\le\musp{M}$.
\item\label{rem:annihilator-necessary}
In Proposition~\ref{prop:finite-special-ranks} it is necessary to pass
from $R$ to $R/\ann_R(M)$.
For a field $k$, take $R\coloneq k[x,y]$ and $M\coloneq R/(x,y)$.
Then $R/\ann_R(M)\cong k$ and $\musp{M}=\muloc{M}=1$.
By Hilbert's basis theorem \cite[6.1.4]{IschebeckRao} and the dimension formula
\cite[II.7.2]{Lam2006}, $R$ is Noetherian with $\dim R=2$.
Proposition~\ref{prop:ring-dimension-bound} and
Remark~\ref{prop:special-rank-basic}\ref{prop:countable-special-rank} now give
$\aleph_0\le\muloc{R}\le\musp{R}\le\aleph_0$.
\end{enumerate}
\end{remark}

\begin{lemma}\label{lem:dimred}
Let $A$ be Noetherian and let $M$ be a finitely generated faithful
$A$-module. Put $b\coloneq\muloc{M}$. If $\musp{M}>b$, then
$b<\aleph_0$, $\dim A=1$, and $\musp{M}=b+1$.
\end{lemma}
\begin{proof}
Remark~\ref{prop:special-rank-basic}\ref{prop:countable-special-rank} gives
$b<\musp{M}\le\aleph_0$, so $b<\aleph_0$ and
Proposition~\ref{prop:finite-special-ranks} gives $\dim A\le1$.
If $\dim A=0$, then $A$ is Artinian and Proposition~\ref{prop:artinian-modules}
gives $\musp{M}=b$, a contradiction.
Hence $\dim A=1$, and Corollary~\ref{lem:one-dimensional-generator-bound}
gives $b<\musp{M}\le b+1$.
\end{proof}

For torsion and rank we follow Bruns and Herzog \cite[\S~1.4]{BrunsHerzog1998}.
For the set $S$ of non-zero-divisors of $R$, the \emph{total ring of fractions}
is $Q(R)\coloneq S^{-1}R$.
For an $R$-module $M$, its torsion submodule is
$T(M)\coloneq\ker(M\to S^{-1}M)$.
We call $M$ \emph{torsion-free} if $T(M)=0$ and \emph{torsion} if $T(M)=M$.
For $R\ne0$ and $r\in\mathbb Z_{\ge0}$, write $\rk_R(M)\coloneq r$
if $S^{-1}M\cong Q(R)^r$. Over a domain $D$ with fraction field
$\Frac(D)$ this gives
$\rk_D(M)=\dim_{\Frac(D)}(M\otimes_D\Frac(D))$.

\begin{lemma}\label{lem:lattice-embeddings}
Let $M$ be a finitely generated module over $R\ne0$ with
$T(M)=0$ and $\rk_R(M)=r$. Then
$R^r\hookrightarrow M\hookrightarrow R^r$. Consequently,
$\musp{M}=\musp{R^r}$ and $\muloc{M}=r\muloc{R}$.
\end{lemma}

Over a Noetherian ring, Bruns and Herzog
\cite[1.4.3(a),(b)]{BrunsHerzog1998} obtain
$R^r\hookrightarrow M$ for a module of rank $r$
with a finite free presentation. Their exercise
\cite[1.4.18]{BrunsHerzog1998} asks for the embedding
$M\hookrightarrow R^r$ under the hypotheses of Lemma~\ref{lem:lattice-embeddings}.
\begin{proof}
Identify $M$ with its image in $S^{-1}M\cong Q(R)^r$.
Clearing denominators in a finite generating set of $M$ gives
$s\in S$ with $sM\subseteq R^r$. Conversely, write each standard basis
vector of $Q(R)^r$ as $e_i=x_i/t_i$ with $x_i\in M$ and $t_i\in S$.
For $t\coloneq\prod_{i=1}^r t_i$ we have
$te_i=(\prod_{j\ne i}t_j)x_i\in M$, so $tR^r\subseteq M$.
Since $s,t\in Q(R)^\times$, we obtain
$R^r\xhookrightarrow{t}M\xhookrightarrow{s}R^r$.
These inclusions and their localizations give
$\musp{M}=\musp{R^r}$ and $\muloc{M}=\muloc{R^r}=r\muloc{R}$
by Lemma~\ref{lem:add}.
\end{proof}

Write $\MinSpec R$ for the set of minimal primes of $R$.

\begin{lemma}[Critical minimal prime]\label{lem:critical}
Let $A$ be Noetherian and let $M$ be a finitely generated faithful
$A$-module. Put $b\coloneq\muloc{M}$. If $\musp{M}>b$, then there is
$\mathfrak p\in\MinSpec A$ with $\dim A/\mathfrak p=1$ such that
$\musp[\mathfrak n]{M}=b$ for all $\mathfrak n\in V(\mathfrak p)$.
\end{lemma}
\begin{proof}
By Lemma~\ref{lem:dimred}, $\dim A=1$ and $\musp{M}=b+1<\aleph_0$.
Choose $N\subseteq M$ with $\mu(N)=b+1$.
For $\mathfrak p\in\Spec A$ and $\mathfrak n\in\MaxSpec A$
with $\mathfrak p\subseteq\mathfrak n$,
Remark~\ref{prop:special-rank-basic}\ref{prop:special-rank-localization} gives
\[
 \mu_{\mathfrak p}(N)\le\musp[\mathfrak p]{M}\le\musp[\mathfrak n]{M}\le b.
\]
By Theorem~\ref{prop:forster}, some $\mathfrak p\in\Supp N$ satisfies
$b+1\le\mu_{\mathfrak p}(N)+\dim A/\mathfrak p$.
Hence $\dim A/\mathfrak p=1$, $\mathfrak p\in\MinSpec A$ and
$\mu_{\mathfrak p}(N)=b$. Every $\mathfrak n\in V(\mathfrak p)$
other than $\mathfrak p$ is maximal, so the inequalities above are
equalities on $V(\mathfrak p)$.
\end{proof}

For every Noetherian ring $R$, $|\MinSpec R|<\aleph_0$
by \cite[17.29]{AltmanKleiman}.

\begin{proposition}\label{prop:component-computation}
Let $R$ be Noetherian with $\dim R\le1$ and $M$ a finitely generated
$R$-module.
Write $\{\mathfrak p_1,\ldots,\mathfrak p_s\}\coloneq
\{\mathfrak p\in\MinSpec R\mid\dim R/\mathfrak p=1\}$.
Put $D_i\coloneq R/\mathfrak p_i$,
$\ell_i\coloneq\length_{R_{\mathfrak p_i}}(M_{\mathfrak p_i})$ and
$T\coloneq\{i\mid\ell_i>0\}$.
For $\mathfrak m\in\MaxSpec R$, set
$h_{\mathfrak m}\coloneq\musp[R_{\mathfrak m}]
{H^0_{\mathfrak mR_{\mathfrak m}}(M_{\mathfrak m})}$. Then
\begin{equation}\label{eq:component-computation}
 \musp[\mathfrak m]{M}=h_{\mathfrak m}
 +\sum_{\substack{i\in T\\\mathfrak p_i\subseteq\mathfrak m}}
 \ell_i\musp[\mathfrak m/\mathfrak p_i]{D_i}.
\end{equation}
\end{proposition}
\begin{proof}
Set $B\coloneq R_{\mathfrak m}$, $\mathfrak n\coloneq\mathfrak mB$
and $Y\coloneq M_{\mathfrak m}$. For $\mathfrak p_i\subseteq\mathfrak m$,
$B_{\mathfrak p_iB}\cong R_{\mathfrak p_i}$ and
$Y_{\mathfrak p_iB}\cong M_{\mathfrak p_i}$, so
$\length_{B_{\mathfrak p_iB}}(Y_{\mathfrak p_iB})=\ell_i$.
Since $\dim R\le1$ and $\Supp Y=V(\ann_B(Y))$ \cite[13.4(3)]{AltmanKleiman},
\[
 \Supp Y\setminus\{\mathfrak n\}
 =\{\mathfrak p_iB\mid i\in T,\ \mathfrak p_i\subseteq\mathfrak m\}.
\]
For $Y=0$ the formula is immediate. If $\dim Y=0$, then
$\Supp Y=\{\mathfrak n\}$, so $Y=H^0_{\mathfrak n}(Y)$
and $\musp[\mathfrak m]{M}=h_{\mathfrak m}$.

Otherwise $\dim Y=\dim B=1$. By Proposition~\ref{prop:ikeda-computation}
and the associativity formula \cite[14.7]{Matsumura},
\[
 \musp[\mathfrak m]{M}
 =h_{\mathfrak m}+e_{\mathfrak n}(Y)
 =h_{\mathfrak m}+
 \sum_{\substack{i\in T\\\mathfrak p_i\subseteq\mathfrak m}}
 \ell_i e_{\mathfrak n/\mathfrak p_iB}(B/\mathfrak p_iB).
\]
Since $B/\mathfrak p_iB\cong(D_i)_{\mathfrak m/\mathfrak p_i}$ and
$\dim(B/\mathfrak p_iB)=1$, Proposition~\ref{prop:ikeda-computation}
applied to this domain gives
\[
 e_{\mathfrak n/\mathfrak p_iB}(B/\mathfrak p_iB)
 =\musp[\mathfrak m/\mathfrak p_i]{D_i}.\qedhere
\]
\end{proof}

We write PID for principal ideal domain.
A discrete valuation ring (DVR) is a local PID $B$ with $\dim B=1$.

\begin{lemma}\label{lem:dvr}
Let $(B,\mathfrak m)$ be a Noetherian local ring with $\dim B=1$
and $X$ a finitely generated faithful $B$-module.
If $\musp[\mathfrak q]{X}=\musp{X}$ for some
$\mathfrak q\in\MinSpec B$, then $B$ is a DVR and
$X\cong B^b$, where $b\coloneq\musp{X}<\aleph_0$.
In particular, $e_{\mathfrak m}(X)=\length_{B_{\mathfrak q}}(X_{\mathfrak q})=b$.
\end{lemma}
\begin{proof}
Put $\ell\coloneq\length_{B_{\mathfrak q}}(X_{\mathfrak q})$.
Since $B_{\mathfrak q}$ is Artinian, every $B_{\mathfrak q}$-submodule
$U\subseteq X_{\mathfrak q}$ satisfies
$\mu(U)\le\length(U)\le\ell<\aleph_0$.
Proposition~\ref{prop:component-computation} now gives
\[
 b=\musp[\mathfrak q]{X}\le\ell
 \le\ell\musp[B/\mathfrak q]{B/\mathfrak q}\le\musp{X}=b.
\]
Since $\Supp X=V(\ann_B(X))=\Spec B$, we have
$\length_{B_{\mathfrak r}}(X_{\mathfrak r})>0$ for all $\mathfrak r\in\MinSpec B$.
Thus \eqref{eq:component-computation} gives $\MinSpec B=\{\mathfrak q\}$,
$H^0_{\mathfrak m}(X)=0$ and, since $\ell>0$,
$\musp[B/\mathfrak q]{B/\mathfrak q}=1$.

By Proposition~\ref{prop:ikeda-computation}, $e_{\mathfrak m}(X)=b$.
Choose $U\subseteq X_{\mathfrak q}$ with $\mu(U)=b$.
Then $\length(U)=b=\ell$, so $U=X_{\mathfrak q}$.
By Nakayama's lemma \cite[2.2.4(b)]{IschebeckRao},
$\length_{B_{\mathfrak q}}(X_{\mathfrak q}/\mathfrak qX_{\mathfrak q})=\ell$,
whence $\mathfrak qX_{\mathfrak q}=0$.

Put $K\coloneq\ker(X\to X_{\mathfrak q})$.
Since $\Spec B=\{\mathfrak q,\mathfrak m\}$ and $K_{\mathfrak q}=0$,
$\Supp K\subseteq\{\mathfrak m\}$. If $K\ne0$, then
$\sqrt{\ann_B(K)}=\mathfrak m$, so $\mathfrak m^sK=0$ for some $s\ge1$.
In either case
$\length_B(K)<\aleph_0$ and
$\mathfrak qX\subseteq K\subseteq H^0_{\mathfrak m}(X)=0$,
so $\mathfrak q\subseteq\ann_B(X)=0$.
Now $\musp{B}=1$, so $B$ is a DVR. Since $\mathfrak q=0$ and $K=0$,
the localization map $X\to X_{(0)}\cong\Frac(B)^b$ is injective.
Thus $T(X)=0$ and the structure theorem over a PID \cite[5.41(1)]{AltmanKleiman}
gives $X\cong B^b$.
\end{proof}

\begin{remark}\label{rem:local-consequences}
Let $X$ be a finitely generated module over a Noetherian local ring
$(B,\mathfrak m)$.
\begin{enumerate}[label=\textup{(\roman*)}]
\item\label{lem:local-computation}
If $L\subseteq X$ and $\dim(X/L)=1$, then $\mu(L)<\musp{X}$.

We have $\mu(L)<\aleph_0$, so assume $\musp{X}<\aleph_0$.
Then $1=\dim(X/L)\le\dim X\le1$ by
Proposition~\ref{prop:finite-special-ranks}.
By Lemma~\ref{lem:ann} we may work over $A\coloneq B/\ann_B(X)$.
We have $H^0_{\mathfrak m}(L)\subseteq H^0_{\mathfrak m}(X)$ and
$\length(L_{\mathfrak q})\le\length(X_{\mathfrak q})$ for
$\mathfrak q\in\MinSpec A$.
Since $\dim(X/L)=1$, some such $\mathfrak q$ satisfies
$(X/L)_{\mathfrak q}\ne0$, whence
$\length(L_{\mathfrak q})<\length(X_{\mathfrak q})$.
Thus \eqref{eq:component-computation} gives $\mu(L)\le\musp{L}<\musp{X}$.

\item\label{lem:rigidity}
Put $b\coloneq\musp{X}$ and suppose $\mu_{\mathfrak q}(X)=b$ for some
$\mathfrak q\in\Spec B\setminus\{\mathfrak m\}$. Then
$\mu(\mathfrak m^nX)=b$ for $n\ge0$, and for a $B$-linear map
$f\colon X\to Y$ it suffices to test injectivity at $\mathfrak q$.

Assume $X\ne0$ and put $I\coloneq\ann_B(X)$ and $A\coloneq B/I$.
Since $b=\mu_{\mathfrak q}(X)<\aleph_0$,
Proposition~\ref{prop:finite-special-ranks} gives $\muloc{A}<\aleph_0$.
Thus $\dim A\le1$ by Proposition~\ref{prop:ring-dimension-bound}.
As $b>0$, we have $\mathfrak q\in\Supp X$ and
$I\subseteq\mathfrak q\subsetneq\mathfrak m$, so $\dim A=1$.
Now $b=\mu_{\mathfrak q}(X)\le\musp[\mathfrak q]{X}\le\musp{X}=b$.
By Lemma~\ref{lem:dvr} applied over $A$ at $\mathfrak qA$,
$A$ is a DVR, $\mathfrak qA=0$ and $X\cong A^b$. If $\ker f_{\mathfrak q}=0$,
then $\ker f\subseteq\ker(X\to X_{\mathfrak q})=0$.

For a uniformizer $\pi$ of $A$, multiplication by $\pi^n$ gives
$X\cong\mathfrak m^nX$. For $f\colon X\to X$, $x\mapsto\pi x$,
we have $f_{\mathfrak q}\in\operatorname{Aut}(X_{\mathfrak q})$ but
$f(X)=\mathfrak mX\subsetneq X$. Thus the same test fails for
surjectivity and for isomorphisms in general.
\end{enumerate}
\end{remark}

A finitely generated projective module $P$ over $R\ne0$ has
\emph{constant rank} $r$ if $P_{\mathfrak p}\cong R_{\mathfrak p}^r$
for every $\mathfrak p\in\Spec R$ \cite[I, \S~2]{Weibel2013}.

\begin{proof}[Proof of Theorem~\ref{thm:connected}]
By Lemma~\ref{lem:ann} we may work over $A$. Put $b\coloneq\muloc{M}$.
First assume \ref{thm:connected-gap}, so $\musp{M}>b$.
Choose $\mathfrak p$ as in Lemma~\ref{lem:critical}.
For $\mathfrak n\in V(\mathfrak p)\cap\MaxSpec A$,
$\dim A_{\mathfrak n}=1$ by Lemma~\ref{lem:dimred} and
$\ann_{A_{\mathfrak n}}(M_{\mathfrak n})=(\ann_A M)A_{\mathfrak n}=0$
by \cite[3.14]{AtiyahMacdonald}. By Lemma~\ref{lem:dvr} applied at
$\mathfrak pA_{\mathfrak n}$, $A_{\mathfrak n}$ is a DVR,
$\mathfrak pA_{\mathfrak n}=0$ and $M_{\mathfrak n}\cong A_{\mathfrak n}^b$.

For $\mathfrak r\in V(\mathfrak p)$ choose
$\mathfrak n\in\MaxSpec A$ with $\mathfrak r\subseteq\mathfrak n$.
Further localization gives $\mathfrak pA_{\mathfrak r}=0$.
For $\mathfrak r\notin V(\mathfrak p)$, we have
$\mathfrak pA_{\mathfrak r}=A_{\mathfrak r}$.
Thus $V(\mathfrak p)=\Spec A\setminus\Supp\mathfrak p$ is open
since $\mathfrak p$ is finitely generated. By connectedness
$V(\mathfrak p)=\Spec A$, whence $\mathfrak p=0$
by \cite[1.3.15]{IschebeckRao}. The DVR criterion
\cite[8.6.1]{IschebeckRao} makes $A$ Dedekind, and the local criterion
\cite[2.2.8]{IschebeckRao} makes the finitely presented module $M$
projective of constant rank $b$.

It remains to compute both numbers when $A$ is Dedekind and $M$ is
projective. Then $r\coloneq\rk_A(M)>0$ and $T(M)=0$.
For $\mathfrak n\in\MaxSpec A$, $A_{\mathfrak n}$ is a PID, so
$\musp[\mathfrak n]{A}=1$.
Lemma~\ref{lem:lattice-embeddings} gives
$\muloc{M}=r$ and $\musp{M}=\musp{A^r}$.
If $A$ is factorial, it is a PID, so
$\musp{A^r}=r$ by Proposition~\ref{prop:pid-generator-monotonicity}.

If $A$ is nonfactorial, take a nonprincipal ideal $J$ and put
$N\coloneq A^{r-1}\oplus J\subseteq A^r$.
Then $N$ is projective, $\rk_A(N)=r$ and $N\not\cong A^r$
by uniqueness in the Steinitz decomposition \cite[8.8.8]{IschebeckRao}.
Thus $\mu(N)>r$ by \cite[2.2.15]{IschebeckRao}, while
$\mu(N)\le\musp{A^r}\le r+1$ by
Corollary~\ref{lem:one-dimensional-generator-bound}. Hence
$\musp{M}=r+1>\muloc{M}=r$.
\end{proof}

\begin{remark}\label{ex:connected-gap}
Over a nonfactorial Dedekind domain $A$, the nonzero finitely generated
projective modules in Theorem~\ref{thm:connected} are precisely the modules
$M\cong A^{r-1}\oplus I$, where $r\ge1$ and $0\ne I\subseteq A$ is an ideal.
Indeed, for the rank-one summand $L$ in the Steinitz decomposition,
Lemma~\ref{lem:lattice-embeddings} gives $L\hookrightarrow A$.
Conversely, every nonzero ideal of $A$ is projective.
\end{remark}

\section{Generalizations and corollaries}\label{sec:arbitrary}\label{sec:ambient}

\begin{proposition}\label{prop:product-special-ranks}
Let $R\coloneq\prod_{i=1}^tR_i$ with $t\ge1$, and let $M$ be an $R$-module.
Write $M_i\coloneq e_iM$, where $e_i$ is the $i$-th coordinate idempotent.
Then
$\mu(M)=\max_i\mu_{R_i}(M_i)$, $\musp{M}=\max_i\musp[R_i]{M_i}$, and $\muloc{M}=\max_i\muloc[R_i]{M_i}$.
\end{proposition}
For $M=R$, the second equality was proved in \cite[4.1(a)]{Clark2018}.
\begin{proof}
Put $\kappa\coloneq\max_i\mu_{R_i}(M_i)$.
For $\kappa<\aleph_0$ apply \cite[2.5(ii)]{DoughertyKimKulosman2009}.
For $\kappa\ge\aleph_0$, projection and the union of generating sets give
$\kappa\le\mu(M)\le\sum_i\mu_{R_i}(M_i)=\kappa$.
By \cite[1.5.19]{IschebeckRao},
$N=\bigoplus_i e_iN$ for $N\subseteq M$.
Hence $\musp{M}=\sup_{N\subseteq M}\max_i\mu_{R_i}(e_iN)
=\max_i\musp[R_i]{M_i}$.
By \cite[1.5.22]{IschebeckRao}, the maximal ideals of $R$ are
$\mathfrak m=\mathfrak m_i\times\prod_{j\ne i}R_j$,
$\mathfrak m_i\in\MaxSpec R_i$, up to reordering.
Since $e_i/1=1$ in $R_{\mathfrak m}$,
$R_{\mathfrak m}\cong(R_i)_{\mathfrak m_i}$ and
$M_{\mathfrak m}\cong(M_i)_{\mathfrak m_i}$.
Hence $\muloc{M}=\max_i\muloc[R_i]{M_i}$.
\end{proof}

\begin{corollary}\label{cor:all}
Let $M\ne0$ be a finitely generated $R$-module such that
$A\coloneq R/\ann(M)$ is Noetherian. Write
$A\cong\prod_{i=1}^s A_i$ and $M\cong\bigoplus_{i=1}^sM_i$
for the decompositions indexed by the connected components of $\Spec A$.
Set $b_i\coloneq \muloc[A_i]{M_i}$ and $B\coloneq \max_i b_i$.
Let $J$ be the set of indices $i$ for which $A_i$ is a nonfactorial
Dedekind domain and $M_i$ is projective over $A_i$.
Then $b_i=\rk_{A_i}(M_i)$ for $i\in J$,
$\muloc[R]{M}=B$ and
$\musp[R]{M}=\max\bigl(\{B\}\cup\{b_i+1\mid i\in J\}\bigr)$.
Consequently, the following conditions are equivalent.
\begin{enumerate}[label=\textup{(\roman*)}]
\item\label{cor:all-gap} $\musp[R]{M}\ne\muloc[R]{M}$\textup{;}
\item\label{cor:all-component} $B\in\{b_j\mid j\in J\}$.
\end{enumerate}
In this case $\musp[R]{M}=B+1$.
\end{corollary}
\begin{proof}
By \cite[10.17]{AndersonFuller1992}, $A$ is a finite product of
indecomposable rings, whose spectra are the connected components of $\Spec A$.
Work over $A$ by Lemma~\ref{lem:ann}. For each coordinate idempotent
$e_i$, we have $\ann_{A_i}(M_i)=e_i\ann_A(M)=0$ and $M_i\ne0$.
Theorem~\ref{thm:connected} gives $\musp[A_i]{M_i}=b_i$ for $i\notin J$
and $\musp[A_i]{M_i}=b_i+1$ for $i\in J$.
Proposition~\ref{prop:product-special-ranks} now gives both formulas.
For $j\in J$, $b_j=\rk_{A_j}(M_j)<\aleph_0$ and $b_j\le B$,
so $b_j+1>B$ if and only if $b_j=B$.
\end{proof}

\begin{example}\label{ex:component-masking}
Let $D$ be a nonfactorial Dedekind domain, let $k$ be a field, and set
$R\coloneq D\times k$. Consider the $R$-modules
$M\coloneq D\oplus k^2$ and $M'\coloneq D^2\oplus k$.
Then
$\musp{M}=\muloc{M}=2$, $\musp{M'}=3$, and $\muloc{M'}=2$.
Indeed, for $r=1,2$, Theorem~\ref{thm:connected} gives
$\muloc[D]{D^r}=r$ and $\musp[D]{D^r}=r+1$, whereas
$\muloc[k]{k^r}=\musp[k]{k^r}=r$. Apply Corollary~\ref{cor:all}.
\end{example}

\begin{corollary}\label{cor:ambient}
Let $M\ne0$ be a finitely generated $R$-module. Put
$I\coloneq\ann_R(M)$ and $B\coloneq\muloc{M}$, and suppose
$R/I$ is Noetherian.
The following conditions are equivalent.
\begin{enumerate}[label=\textup{(\roman*)}]
\item\label{cor:ambient-ineq}
$\musp{M}\ne\muloc{M}$\textup{;}
\item\label{cor:ambient-general}
for some $\mathfrak p\in V(I)$,
$R/\mathfrak p$ is a nonfactorial Dedekind domain and
$M/\mathfrak pM$ is projective of rank $B$ over $R/\mathfrak p$.
\end{enumerate}
In this case $B<\aleph_0$ and $\musp{M}=B+1$.
\end{corollary}
\begin{proof}
Write $A\coloneq R/I\cong\prod_i A_i$ and $M\cong\bigoplus_i M_i$
as in Corollary~\ref{cor:all}, so $\ann_{A_i}(M_i)=0$.
Under \ref{cor:ambient-ineq}, the same corollary gives a nonfactorial
Dedekind component $A_i$ with $M_i$ projective and $\rk_{A_i}(M_i)=B$.
For $\mathfrak p\coloneq\ker(R\twoheadrightarrow A_i)$ we have
$R/\mathfrak p\cong A_i$ and $\mathfrak p/I=\ker(A\to A_i)$.
Thus $M/\mathfrak pM\cong M_i$ by \cite[2.4(i)]{DoughertyKimKulosman2009},
proving \ref{cor:ambient-general}.

Conversely, fix $\mathfrak p$ as in \ref{cor:ambient-general} and put
$D\coloneq R/\mathfrak p$, $N\coloneq M/\mathfrak pM$.
Since $M_{\mathfrak m}\ne0$ for some $\mathfrak m\in\MaxSpec R$,
$1\le B=\rk_D(N)\le\mu_D(N)<\aleph_0$, so $\ann_D(N)=0$.
By Theorem~\ref{thm:connected} and
Remark~\ref{prop:special-rank-basic}\ref{prop:special-rank-quotient},
$B<B+1=\musp[D]{N}\le\musp[R]{M}$.
This proves \ref{cor:ambient-ineq}, and Corollary~\ref{cor:all}
gives $\musp{M}=B+1$.
\end{proof}

\begin{proposition}\label{prop:projective-local-rank}
Let $M$ be a finitely generated projective module over $R\ne0$.
There is a finite decomposition $R\cong\prod_{\alpha=1}^t R_\alpha$
with $R_\alpha\ne0$ such that each $M_\alpha\coloneq M\otimes_R R_\alpha$
has constant rank $r_\alpha$ over $R_\alpha$.
For any such decomposition, put $\ell_\alpha\coloneq\muloc[R_\alpha]{R_\alpha}$.
Then $\muloc{M}=\max_\alpha r_\alpha\ell_\alpha$.
In particular, if $M$ has constant rank $r$, then $\muloc{M}=r\muloc{R}$.
\end{proposition}
\begin{proof}
For the decomposition by rank, see
\cite[I.2.2.4, pp.~12--13]{Weibel2013}.
For every maximal ideal $\mathfrak m$ of $R_\alpha$,
$(M_\alpha)_{\mathfrak m}\cong(R_\alpha)_{\mathfrak m}^{r_\alpha}$,
so Lemma~\ref{lem:add} gives
$\musp[\mathfrak m]{M_\alpha}=r_\alpha\musp[\mathfrak m]{R_\alpha}$.
Taking suprema and applying Proposition~\ref{prop:product-special-ranks}
gives the formula. For constant rank take $t=1$.
\end{proof}

\begin{corollary}\label{cor:ambient-cases}
Let $R$ be Noetherian and let $M\ne0$ be a finitely generated $R$-module.
Put $I\coloneq\ann_R(M)$ and $B\coloneq\muloc{M}$.
Write $R\cong\prod_\alpha R_\alpha$ and $M\cong\bigoplus_\alpha M_\alpha$
for the decompositions indexed by the connected components of $\Spec R$, and put
$I_\alpha\coloneq\ann_{R_\alpha}(M_\alpha)$.
In each of the following cases, $\musp{M}>B$ is equivalent to the
indicated condition.
\begin{enumerate}[label=\textup{(\alph*)}]
\item\label{cor:ambient-nilpotent}
If $I$ is nilpotent\textup{:} some $R_\alpha/I_\alpha$ is a nonfactorial
Dedekind domain over which $M_\alpha$ is projective of rank $B$.
\item\label{cor:ambient-projective}\label{rem:infinite-components}
If $M$ is projective\textup{:} some $R_\alpha$ is a nonfactorial
Dedekind domain with $\rk_{R_\alpha}(M_\alpha)=B$.
\item\label{cor:ambient-constant-rank}
If $M$ is projective of constant rank $r>0$\textup{:}
$R$ has the decomposition in
Theorem~\ref{prop:ring-classification-literature}\ref{intro:ring-list}.
\item\label{cor:ambient-constant-rank-connected}\label{cor:ambient-connected}
If $R$ is connected and $M$ is projective, or if $R$ is a domain
and $T(M)=0$\textup{:} $R$ is a nonfactorial Dedekind domain.
\end{enumerate}
If $\musp{M}>B$, then in \ref{cor:ambient-projective} we have
$M_\alpha=0$ whenever $\muloc[R_\alpha]{R_\alpha}\ge\aleph_0$,
and in \ref{cor:ambient-constant-rank} we have $B=r$.
\end{corollary}
For $M=R$, part~\ref{cor:ambient-constant-rank} recovers
Theorem~\ref{prop:ring-classification-literature}.
\begin{proof}
Put $A\coloneq R/I$.
In \ref{cor:ambient-nilpotent}, $I=\prod_\alpha I_\alpha$ and
$A\cong\prod_\alpha(R_\alpha/I_\alpha)$.
Since each $I_\alpha$ is nilpotent,
$\Spec(R_\alpha/I_\alpha)\to\Spec R_\alpha$ is a homeomorphism.
Thus the $R_\alpha/I_\alpha$ are the connected factors of $A$
\cite[7.8]{AndersonFuller1992}. Apply Corollary~\ref{cor:all}.

In \ref{cor:ambient-projective}, apply
Proposition~\ref{prop:projective-local-rank} to the connected components,
with $r_\alpha\coloneq\rk_{R_\alpha}(M_\alpha)$ and
$\ell_\alpha\coloneq\muloc[R_\alpha]{R_\alpha}$.
If $r_\alpha>0$, then $(I_\alpha)_{\mathfrak m}=0$ for all
$\mathfrak m\in\MaxSpec R_\alpha$, so $I_\alpha=0$.
If $r_\alpha=0$, then $M_\alpha=0$ and $I_\alpha=R_\alpha$.
Thus $A\cong\prod_{r_\alpha>0}R_\alpha$, and Corollary~\ref{cor:all} applies.
If $\musp{M}>B$, then $r_\alpha\ell_\alpha\le B<\aleph_0$
by Proposition~\ref{prop:projective-local-rank} and Corollary~\ref{cor:ambient}.
Hence $r_\alpha=0$ and $M_\alpha=0$ whenever $\ell_\alpha\ge\aleph_0$.

In \ref{cor:ambient-constant-rank}, $T(M)=0$ and
$\rk_R(M)=r$.
If $\musp{R}=\muloc{R}$, then by Lemmas~\ref{lem:lattice-embeddings}
and~\ref{lem:add} we have $\musp{M}=\musp{R^r}=\muloc{R^r}=B$.
Thus $\musp{M}>B$ implies $\musp{R}>\muloc{R}$, so
Theorem~\ref{prop:ring-classification-literature} gives the decomposition.
Conversely, in that decomposition every maximal localization is a
principal ideal ring, so $\muloc{R}=1$ and $B=r\muloc{R}=r$.
Apply \ref{cor:ambient-projective} to any nonfactorial Dedekind factor.

In \ref{cor:ambient-constant-rank-connected}, for $R$ connected and $M$
projective, \ref{cor:ambient-constant-rank} applies with $r=\rk_R(M)>0$.
For $R$ a domain and $T(M)=0$, we have $I=0$.
Apply Theorem~\ref{thm:connected}, using projectivity of finitely generated
torsion-free modules over Dedekind domains \cite[8.8.6(a)]{IschebeckRao}.
\end{proof}

\begin{corollary}\label{prop:all-modules-equal-ranks}
For a Noetherian ring $R$, the following conditions are equivalent.
\begin{enumerate}[label=\textup{(\roman*)}]
\item\label{prop:all-modules-equal-ranks-all}
$\musp{M}=\muloc{M}$ for every finitely generated $R$-module $M$\textup{;}
\item\label{prop:all-modules-equal-ranks-cyclic}
$\musp[R]{R/I}=\muloc[R]{R/I}$ for every ideal $I\subseteq R$\textup{;}
\item\label{prop:all-modules-equal-ranks-prime}
$\{\mathfrak p\in\Spec R\mid R/\mathfrak p
\text{ is a nonfactorial Dedekind domain}\}=\varnothing$.
\end{enumerate}
\end{corollary}
\begin{proof}
Taking $M=R/I$ in \ref{prop:all-modules-equal-ranks-all} gives
\ref{prop:all-modules-equal-ranks-cyclic}.
For any nonfactorial Dedekind domain $D\coloneq R/\mathfrak p$,
Lemma~\ref{lem:ann} and Theorem~\ref{thm:connected} give
$\musp[R]{D}=2>1=\muloc[R]{D}$.
Hence \ref{prop:all-modules-equal-ranks-cyclic} implies
\ref{prop:all-modules-equal-ranks-prime}.
Finally, \ref{prop:all-modules-equal-ranks-prime} implies
\ref{prop:all-modules-equal-ranks-all} by
Corollary~\ref{cor:ambient}\ref{cor:ambient-general}.
\end{proof}

\begin{example}\label{ex:artinian-polynomial}
If $A$ is Artinian, then $\musp{M}=\muloc{M}$ for every finitely
generated $A[t]$-module $M$.
Indeed, $A[t]$ is Noetherian. For $\mathfrak p\in\Spec A[t]$,
$\mathfrak q\coloneq\mathfrak p\cap A\in\MaxSpec A$, so
$A[t]/\mathfrak p\cong(A/\mathfrak q)[t]/(\mathfrak p/\mathfrak q[t])$
is a prime quotient of a PID and hence a PID.
Apply Corollary~\ref{prop:all-modules-equal-ranks}.
\end{example}

\section{Minimal numbers of relations}\label{sec:applications}

A finitely generated $R$-module $P$ is \emph{stably free} if
$P\oplus R^u\cong R^v$ for some $u,v\ge0$.

\begin{lemma}\label{lem:free-summand-generators}
For a ring $R\ne0$, the following conditions are equivalent:
\begin{enumerate}[label=\textup{(\roman*)}]
\item\label{lem:free-summand-generators-additivity}
$\mu(M\oplus R^q)=\mu(M)+q$ for every finitely generated
$R$-module $M$ and every integer $q\ge0$\textup{;}
\item\label{lem:free-summand-generators-stably-free}
$R$ is Hermite.
\end{enumerate}
\end{lemma}
\begin{proof}
Assume~\ref{lem:free-summand-generators-additivity} and let
$P\oplus R^u\cong R^{r+u}$. Then $\mu(P)+u=r+u$, so
$\mu(P)=r$. As $P$ is projective of constant rank $r$, we have
$P\cong R^r$.

Conversely, suppose $R$ is Hermite. Choose
$\varphi\colon R^t\twoheadrightarrow M\oplus R^q$
with $t\coloneq\mu(M\oplus R^q)$ and put
$Q\coloneq\varphi^{-1}(M\oplus0)$.
The induced surjection $R^t\twoheadrightarrow R^q$ splits, so
$Q\oplus R^q\cong R^t$ and $Q\cong R^{t-q}$.
Since $\varphi(Q)=M\oplus0$, we have $\mu(M)\le t-q$, while
$t\le\mu(M)+\mu(R^q)=\mu(M)+q$.
\end{proof}

Recall that for any ring $R$, a finitely generated $R$-module $M$
and an integer $n\ge\mu_R(M)$,
$\rho_n(M)=\min_{\varphi\colon R^n\twoheadrightarrow M}\mu(\ker\varphi)$
and $\rho(M)=\rho_{\mu(M)}(M)$.

\begin{proposition}\label{prop:relations-fixed}
Let $R$ be Noetherian, $M$ a finitely generated $R$-module
and $n\ge\mu(M)$. Put
\[
  a_n(M)\coloneq\sup_{\mathfrak m\in\MaxSpec R}
  \rho_{n,R_{\mathfrak m}}(M_{\mathfrak m}),\qquad
  \varepsilon(M)\coloneq\rho(M)-a_{\mu(M)}(M).
\]
Then $a_n(M)\le\rho_n(M)$. If $\dim R\le1$, every epimorphism
$\varphi\colon R^n\twoheadrightarrow M$ satisfies
\[
  \mu(\ker\varphi)=\rho_n(M),\qquad
  \rho_n(M)-a_n(M)=\varepsilon(M)\in\{0,1\}.
\]
If also $R\ne0$, then $\rho_n(M)=\rho(M)+n-\mu(M)$.
\end{proposition}
\begin{proof}
If $R=0$, then $M=0$ and $a_n(M)=\rho_n(M)=\varepsilon(M)=0$.
For $R\ne0$, fix $\varphi\colon R^n\twoheadrightarrow M$ and put
$K\coloneq\ker\varphi$. Localizing at $\mathfrak m\in\MaxSpec R$ gives
\[
 \rho_{n,R_{\mathfrak m}}(M_{\mathfrak m})
 \le\mu_{\mathfrak m}(K)\le\mu(K).
\]
Taking the supremum over $\mathfrak m$ and the minimum over $\varphi$
gives $a_n(M)\le\rho_n(M)$.

Assume $\dim R\le1$. For another epimorphism $\psi\colon R^\ell\twoheadrightarrow M$,
put $L\coloneq\ker\psi$. Schanuel's lemma \cite[3.7.1]{IschebeckRao}
gives $K\oplus R^\ell\cong L\oplus R^n$. Since $R$ is Hermite
\cite[II.7.3]{Lam2006}, Lemma~\ref{lem:free-summand-generators} yields
$\mu(K)-n=\mu(L)-\ell$. With $\ell=n$ we obtain $\mu(K)=\rho_n(M)$,
and with $\ell=\mu(M)$ we get $\rho_n(M)-n=\rho(M)-\mu(M)$.

The same argument over $R_{\mathfrak m}$ gives
$\mu_{\mathfrak m}(K)=\rho_{n,R_{\mathfrak m}}(M_{\mathfrak m})$ and
$\mu_{\mathfrak m}(K)-n=\mu_{\mathfrak m}(L)-\ell$.
Taking suprema yields $g(K)=a_n(M)$ and $a_n(M)-n=a_\ell(M)-\ell$.
With $\ell=\mu(M)$, subtraction gives
$\rho_n(M)-a_n(M)=\mu(K)-g(K)=\varepsilon(M)\in\{0,1\}$
by Corollary~\ref{lem:one-dimensional-generator-bound}.
\end{proof}

\begin{example}\label{ex:kaplansky-relations}
Let $R\coloneq\mathbb R[x_0,x_1,x_2]/(x_0^2+x_1^2+x_2^2-1)$,
$v\coloneq(x_0,x_1,x_2)^{\operatorname{T}}$, and
$\varphi\colon R^3\to R$, $u\mapsto v^{\operatorname{T}}u$.
Since the defining polynomial is monic in $x_2$, $R$ is integral
over the subring $\mathbb R[x_0,x_1]$, so
$\dim R=\dim\mathbb R[x_0,x_1]=2$ by \cite[1.4.20(a)]{IschebeckRao}.
Since $\varphi(v)=1$, we have $R^3=Rv\oplus\ker\varphi$.
By \cite[Theorem~3]{Swan1962} with $n=2$, Kaplansky's module
$\ker\varphi\cong R^3/Rv$ is nonfree. As $\ker\varphi$ is projective,
$2=\rk(\ker\varphi)<\mu(\ker\varphi)\le3$.
Every epimorphism $\psi\colon R^3\twoheadrightarrow R$ splits, so
$\mu(\ker\psi)\ge\rk(\ker\psi)=2$, with equality for a coordinate projection.
Thus $\rho_3(R)=2<3=\mu(\ker\varphi)$, so the conclusion of
Proposition~\ref{prop:relations-fixed} fails in dimension two.
\end{example}

\begin{remark}\label{rem:guyot-kernels}
Let $\varphi,\psi\colon R^n\twoheadrightarrow M$ be epimorphisms with $n\ge1$.
Write $x$ and $y$ for the rows formed by the images of the
standard basis under $\varphi$ and $\psi$, respectively.
If $y=\beta(x)g$ for some $\beta\in\operatorname{Aut}_R(M)$ and
$g\in\operatorname{SL}_n(R)$, then $\psi=\beta\circ\varphi\circ g$,
so $\ker\psi=g^{-1}(\ker\varphi)$.
By Guyot \cite[D]{Guyot2022}, such $\beta$ and $g$ exist whenever $M$
is finitely presented and $R$ is an elementary divisor ring or an
almost local-global coherent Pr\"ufer ring.
Under these hypotheses $\ker\varphi\cong\ker\psi$ for any two such
epimorphisms, so we recover the equality
$\mu(\ker\varphi)=\rho_n(M)$ of Proposition~\ref{prop:relations-fixed}.
\end{remark}

Recall that for $n\ge1$,
$\operatorname{rel}_n(R)=\sup_{\varphi\colon R^n\twoheadrightarrow M}\mu(\ker\varphi)$,
where both $M$ and $\varphi$ vary.

\begin{corollary}\label{cor:relations-optimal}
For any ring $R$ and integer $n\ge1$, $\operatorname{rel}_n(R)=\musp{R^n}$.
If $R$ is Noetherian, then
$\operatorname{rel}_n(R)=\sup_{\mu(M)\le n}\rho_n(M)$ and
\[
\operatorname{rel}_n(R)=
\begin{cases}
n+1, & \text{if }R\text{ decomposes as in Theorem~\ref{prop:ring-classification-literature}\ref{intro:ring-list}},\\
n\operatorname{rel}_1(R)=n\displaystyle\sup_{I\subseteq R}\rho_1(R/I),
  & \text{otherwise},
\end{cases}
\]
where $I$ ranges over the ideals of $R$.
\end{corollary}
\begin{proof}
Since $K=\ker(R^n\twoheadrightarrow R^n/K)$ for every $K\subseteq R^n$,
we have $\operatorname{rel}_n(R)=\musp{R^n}$.

Assume now that $R$ is Noetherian. Put $s\coloneq\sup_{\mu(M)\le n}\rho_n(M)$.
For each $K\subseteq R^n$, choose an epimorphism
$\psi\colon R^n\twoheadrightarrow R^n/K$ with $\mu(\ker\psi)=\rho_n(R^n/K)$.
By Schanuel's lemma,
\[
 K\oplus R^n\cong\ker\psi\oplus R^n,\qquad
 \mu(K)\le\mu(\ker\psi)+n=\rho_n(R^n/K)+n\le s+n.
\]
Thus $s\le\musp{R^n}\le s+n$. If $s\ge\aleph_0$, then $s+n=s$,
so $\operatorname{rel}_n(R)=s$.

For $R=0$, $\operatorname{rel}_n(R)=s=0$. Suppose $R\ne0$ and $s<\aleph_0$.
Since $R\hookrightarrow R^n$, we have
$\muloc{R}\le\musp{R}\le\musp{R^n}\le s+n<\aleph_0$.
Proposition~\ref{prop:ring-dimension-bound} gives $\dim R\le1$,
so Proposition~\ref{prop:relations-fixed} yields
$\musp{R^n}=\sup_{K\subseteq R^n}\rho_n(R^n/K)\le s$.
Together with $s\le\musp{R^n}$ this gives $\operatorname{rel}_n(R)=s$.

For any ideal $I$ and epimorphism $\varphi\colon R\twoheadrightarrow R/I$,
the element $\varphi(1)$ generates $R/I$. Hence
$\ker\varphi=\ann_R(\varphi(1))=\ann_R(R/I)=I$ and $\rho_1(R/I)=\mu(I)$.

For the rings in Theorem~\ref{prop:ring-classification-literature}\ref{intro:ring-list},
Corollary~\ref{cor:ambient-cases}\ref{cor:ambient-constant-rank} gives
$\muloc{R^n}=n<\musp{R^n}$. Hence $\musp{R^n}=n+1$ by
Corollary~\ref{cor:ambient}. In all other cases,
$\musp{R}=\muloc{R}$ and Lemma~\ref{lem:add} gives
$\musp{R^n}=n\musp{R}$.
\end{proof}

For a finitely generated projective module $P$ of constant rank $r$ over
a ring $R$, put $\det P\coloneq\bigwedge^rP$, so $\det0=R$ \cite[I, \S~3]{Weibel2013}.

\begin{corollary}\label{cor:relations}\label{lem:dedekind-relation-kernels}
Let $D$ be a Dedekind domain.
\begin{enumerate}[label=\textup{(\roman*)}]
\item\label{cor:relations-dedekind}
Write a finitely generated $D$-module as $M\cong P\oplus T$,
where $P$ is projective, $r\coloneq\rk_D(P)$ and $T=T(M)$.
Choose $T\cong\bigoplus_{j=1}^q D/I_j$ with $I_j\ne0$ and put
$J_T\coloneq\prod_{j=1}^q I_j$ with $J_0\coloneq D$.
For every $n\ge\mu(M)$, $a_n(M)=n-r$ and
$\rho_n(M)=n-r+\varepsilon(M)$, where
\[
\varepsilon(M)=
\begin{cases}
0,&\text{if }J_T\cong\det P,\\
1,&\text{otherwise}.
\end{cases}
\]
\item\label{cor:relations-extremal}
If $D$ is not a field and $n\ge1$, then
\[
\operatorname{rel}_n(D)=\max_{\mu(M)=n}\rho(M)=
\begin{cases}
n,&\text{if }D\text{ is a PID},\\
n+1,&\text{otherwise}.
\end{cases}
\]
For $0\ne a\in D\setminus D^\times$, take $I\coloneq D$ if $D$ is a PID
and any nonprincipal ideal $I$ otherwise. Then
$M\coloneq D/(aI)\oplus(D/aD)^{n-1}$ satisfies
$\mu(M)=a_n(M)=n$ and $\rho(M)=\operatorname{rel}_n(D)$.
\end{enumerate}
\end{corollary}
\begin{proof}
For~\ref{cor:relations-dedekind}, fix $\varphi\colon D^n\twoheadrightarrow M$
and put $K\coloneq\ker\varphi$, $s\coloneq n-r$.
Since $K\subseteq D^n$, $K$ is projective and
$\rk_D(K)=n-\rk_D(M)=s$. Thus $K_{\mathfrak m}\cong D_{\mathfrak m}^s$
for $\mathfrak m\in\MaxSpec D$. By Proposition~\ref{prop:relations-fixed}
over $D$ and its localizations, $a_n(M)=s$ and
$\mu(K)=\rho_n(M)\in\{s,s+1\}$.

The exact sequences
\[
 0\to K\to D^n\xrightarrow{\varphi}M\to0,\qquad
 0\to\bigoplus_{j=1}^q I_j\to P\oplus D^q\to P\oplus T\to0
\]
give, by Schanuel's lemma,
$K\oplus P\oplus D^q\cong D^n\oplus\bigoplus_j I_j$.
Taking determinants gives $\det K\otimes\det P\cong\bigotimes_j I_j\cong J_T$,
where the last isomorphism is multiplication \cite[2.4.10(b)]{IschebeckRao}.
In particular, for $M=T$ we have $J_T\cong\det K$ for every cyclic
decomposition of $T$.
The Steinitz decomposition gives $K\cong D^{s-1}\oplus\det K$ for $s>0$,
while $s=0$ gives $K=0$ and $\det K=D$.
By projectivity of $K$ and invertibility of $\det P$ \cite[Lemma~I.3.1]{Weibel2013},
\[
 \mu(K)=s\Longleftrightarrow K\cong D^s
 \Longleftrightarrow\det K\cong D
 \Longleftrightarrow J_T\cong\det P.
\]

For~\ref{cor:relations-extremal}, Corollary~\ref{cor:relations-optimal}
gives $\sup_{\mu(M)=n}\rho(M)\le\operatorname{rel}_n(D)$
with the stated values of $\operatorname{rel}_n(D)$.
For $M$ as in the statement, choose $\mathfrak m\in\MaxSpec D$ with $a\in\mathfrak m$.
Then $M/\mathfrak mM\cong(D/\mathfrak m)^n$, so
$n=\mu(M/\mathfrak mM)\le\mu(M)\le n$.
Since $T(M)=M$ and $J_M=(aI)(aD)^{n-1}=a^nI\cong I$, part~\ref{cor:relations-dedekind}
gives $a_n(M)=n$ and $\rho(M)=\operatorname{rel}_n(D)$.
\end{proof}

\begin{remark}\label{rem:dedekind-relations}\leavevmode
\begin{enumerate}[label=\textup{(\roman*)}]
\item\label{rem:relations-field}
For a field $k$, Corollary~\ref{cor:relations}\ref{cor:relations-extremal}
fails because $\max_{\mu(M)=n}\rho(M)=0<n=\operatorname{rel}_n(k)$
for every $n\ge1$.
Indeed, $\mu(M)=n$ implies $M\cong k^n$ and $\rho(M)=0$,
while $\mu(\ker(k^n\twoheadrightarrow0))=n$.
\item\label{rem:relation-defect-ring}
The value of $\varepsilon(M)$ is not determined by the factoriality of the
Dedekind domain $D$.
In the notation of Corollary~\ref{cor:relations}\ref{cor:relations-dedekind},
if $D$ is a PID, then $J_T\cong D\cong\det P$ since every nonzero
principal ideal is isomorphic to $D$ and $P$ is free.
Thus $\varepsilon(M)=0$ for every finitely generated $D$-module $M$.
If $D$ is nonfactorial, take $0\ne a\in D\setminus D^\times$
and a nonprincipal ideal $I$. Then $\varepsilon(D/aD)=0$
and $\varepsilon(D/I)=1$.
\end{enumerate}
\end{remark}

\section{Computing the Dilworth number}\label{sec:computation}

The set of associated primes of an $R$-module $M$ is
$\Ass_R M\coloneq\{\ann_R(x)\mid x\in M\}\cap\Spec R$.
For an ideal $J$ of a ring $A$, write $V_{\max}(J)\coloneq V(J)\cap\MaxSpec A$.

\begin{proposition}\label{prop:finite-reduction}
Let $R$ be Noetherian with $\dim R\le1$ and $M$ a finitely generated
$R$-module. As in Proposition~\ref{prop:component-computation}, index
the $\mathfrak p_i\in\MinSpec R$ with $\dim R/\mathfrak p_i=1$ and put
$D_i\coloneq R/\mathfrak p_i$,
$\ell_i\coloneq\length_{R_{\mathfrak p_i}}(M_{\mathfrak p_i})$ and
$T\coloneq\{i\mid\ell_i>0\}$. For $\mathfrak m\in\MaxSpec R$, write
$h_{\mathfrak m}\coloneq\musp[R_{\mathfrak m}]
{H^0_{\mathfrak mR_{\mathfrak m}}(M_{\mathfrak m})}$. Set
\[
 E\coloneq(\Ass_R M\cap\MaxSpec R)\cup
 \bigcup_{\substack{i,j\in T\\i<j}}V_{\max}(\mathfrak p_i+\mathfrak p_j).
\]
Then $|E|<\aleph_0$ and
\[
 \muloc[R]{M}=\max\Bigl(\{0\}\cup
 \{\musp[\mathfrak m]{M}\mid\mathfrak m\in E\}\cup
 \{\ell_i\muloc[D_i]{D_i}\mid i\in T\}\Bigr).
\]
\end{proposition}
\begin{proof}
We have $|\Ass_R M|<\aleph_0$ by \cite[17.17]{AltmanKleiman}, and
$R/(\mathfrak p_i+\mathfrak p_j)$ is Artinian for $i\ne j$.
For $\mathfrak m\in\MaxSpec R$ put $B\coloneq R_{\mathfrak m}$,
$\mathfrak n\coloneq\mathfrak m B$ and $X\coloneq M_{\mathfrak m}$.
If $h_{\mathfrak m}>0$, choose $0\ne x\in H^0_{\mathfrak n}(X)$
and $q\ge1$ minimal with $\mathfrak n^qx=0$. Then
$0\ne\mathfrak n^{q-1}x\subseteq(0:_X\mathfrak n)$.
Hence, by the definition of associated primes and \cite[17.8]{AltmanKleiman},
\[
 h_{\mathfrak m}>0
 \Longleftrightarrow (0:_X\mathfrak n)\ne0
 \Longleftrightarrow \mathfrak n\in\Ass_B X
 \Longleftrightarrow \mathfrak m\in\Ass_R M.
\]
For $\mathfrak m\notin E$ we have $h_{\mathfrak m}=0$ and
$|\{i\in T\mid\mathfrak p_i\subseteq\mathfrak m\}|\le1$.
Thus \eqref{eq:component-computation} gives the upper bound.
Conversely, for $\mathfrak p_i\subseteq\mathfrak m$ we have
$\ell_i\musp[\mathfrak m/\mathfrak p_i]{D_i}\le\musp[\mathfrak m]{M}\le\muloc[R]{M}$. Taking suprema gives the reverse bound.
\end{proof}

\begin{remark}\label{rem:component-artinian}
In Proposition~\ref{prop:finite-reduction}, computing $h_{\mathfrak m}$
reduces to computing Dilworth numbers of finitely generated modules
over local Artinian rings. Indeed, put $B\coloneq R_{\mathfrak m}$
and $H\coloneq H^0_{\mathfrak mB}(M_{\mathfrak m})$. If $H=0$, then
$h_{\mathfrak m}=0$. Otherwise finite generation gives
$(\mathfrak mB)^q\subseteq\ann_B(H)$ for some $q\ge1$.
Thus $B/\ann_B(H)$ is local Artinian and
$h_{\mathfrak m}=\musp[B/\ann_B(H)]{H}$ by Lemma~\ref{lem:ann}.
\end{remark}

\subsection{One-dimensional Noetherian domains}\label{subsec:nonnormal-domains}

\begin{proposition}\label{prop:dedekind-module-ranks}
Let $D$ be a Dedekind domain and let $M$ be a finitely
generated $D$-module. Put $r\coloneq\rk(M/T(M))$. Then
\[
 (\muloc{M},\musp{M})=
 \begin{cases}
 (\mu(M),\mu(M)),&T(M)\ne0,\\
 (r,r+1),&T(M)=0,\ r>0,\ D\text{ nonfactorial},\\
 (r,r),&\text{otherwise}.
 \end{cases}
\]
\end{proposition}
\begin{proof}
Each $D_{\mathfrak m}$ is a PID, so Proposition~\ref{prop:pid-generator-monotonicity}
gives $\muloc{M}=g(M)$. If $T(M)=0$, then $M$ is projective and
$g(M)=r$. The conclusion follows from Theorem~\ref{thm:connected}
for $M\ne0$ and is clear for $M=0$.

If $T(M)\ne0$, choose $\mathfrak m\in\Supp T(M)\cap\MaxSpec D$.
Since $M\cong(M/T(M))\oplus T(M)$,
\[
 g(M)\ge\mu_{\mathfrak m}(M)=r+\mu_{\mathfrak m}(T(M))\ge r+1.
\]
For $N\subseteq M$ we have $\mu_{(0)}(N)\le r$ and
$g(N)\le\muloc{M}=g(M)$. Thus Theorem~\ref{prop:forster} gives
\[
 \mu(N)\le\max\{r+1,g(N)\}\le g(M)\le\mu(M)\le\musp{M}.
\]
Taking the supremum over $N$ yields $\musp{M}=g(M)=\mu(M)$.
\end{proof}

\begin{remark}\label{rem:rank-two-maximizers}
Let $D$ be a nonnormal Noetherian domain with $\dim D=1$ and $\musp[D]{D}=2$.
Choose $a,b\in D$ with $b\ne0$ and $a/b\in\overline D\setminus D$.
Since $0\ne b\in(bD:a)\subsetneq D$, we have
$0<|V_{\max}(bD:a)|<\aleph_0$. For $\mathfrak n\in\MaxSpec D$,
\[
 a/b\in D_{\mathfrak n}
 \Longleftrightarrow sa\in bD\text{ for some }s\in D\setminus\mathfrak n
 \Longleftrightarrow (bD:a)\nsubseteq\mathfrak n.
\]
Thus $a/b\in\overline{D_{\mathfrak n}}\setminus D_{\mathfrak n}$
for $\mathfrak n\in V_{\max}(bD:a)$, so $D_{\mathfrak n}$ is not a DVR
and $\musp[\mathfrak n]{D}=2$.
\end{remark}

For a Noetherian local ring $(A,\mathfrak n)$, write
$H_A(j)\coloneq\length_A(\mathfrak n^j/\mathfrak n^{j+1})$
for its Hilbert function.

\begin{lemma}[Rossi {\cite[2.3, 3.1(1),(4)]{Rossi2011}}]\label{lem:hilbert-bounds}
Let $(A,\mathfrak n)$ be a Cohen--Macaulay local ring with $\dim A=1$.
For $j\ge0$,
$\min\{j+1,e_{\mathfrak n}(A)\}\le H_A(j)\le e_{\mathfrak n}(A)$.
\end{lemma}

\begin{corollary}\label{cor:maximizing-power}
Let $D$ be a Noetherian domain with $\dim D=1$ and
$d\coloneq\musp[D]{D}<\aleph_0$. Fix $\mathfrak n\in\MaxSpec D$.
The following conditions are equivalent:
\begin{enumerate}[label=\textup{(\roman*)}]
\item\label{cor:maximizing-power-local} $\musp[\mathfrak n]{D}=d$\textup{;}
\item\label{cor:maximizing-power-layer}
$\dim_{D/\mathfrak n}(\mathfrak n^{d-1}/\mathfrak n^d)=d$.
\end{enumerate}
In this case $\mu_D(\mathfrak n^{d-1})=d$.
\end{corollary}
\begin{proof}
Put $A\coloneq D_{\mathfrak n}$. By Proposition~\ref{prop:ikeda-computation},
$e_{\mathfrak n A}(A)=\musp[\mathfrak n]{D}\le d$.
By Lemma~\ref{lem:hilbert-bounds},
\[
 \dim_{D/\mathfrak n}(\mathfrak n^{d-1}/\mathfrak n^d)
 =H_A(d-1)=\musp[\mathfrak n]{D}.
\]
Under \ref{cor:maximizing-power-local}, Nakayama's lemma yields
$d=\mu_{\mathfrak n}(\mathfrak n^{d-1})\le\mu_D(\mathfrak n^{d-1})\le d$.
\end{proof}

\subsection{Orders}\label{subsec:orders}

Throughout this subsection, let $R$ be a PID with $\dim R=1$,
let $F\coloneq\Frac(R)$ and let $L/F$ be a finite extension.
Put $N\coloneq[L:F]$.
An $R$-\emph{order} in $L$ is a unital $R$-subalgebra $D\subseteq L$
with $\mu_R(D)<\aleph_0$ and $F\otimes_R D\cong L$ via multiplication
\cite[9.3.1, 10.2.1]{Voight2021}.
Thus $L=(R\setminus\{0\})^{-1}D=\Frac(D)$.
For any such $D$, put $r\coloneq\muloc[D]{D}$ and $d\coloneq\musp[D]{D}$.
Since $D$ is finite over $R$, it is Noetherian with $\dim D=\dim R=1$.
As $D$ is torsion-free over $R$, we have $D\cong R^N$ as $R$-modules.
For each ideal $I\subseteq D$, Proposition~\ref{prop:pid-generator-monotonicity}
gives $\mu_D(I)\le\mu_R(I)\le\mu_R(D)=N$, whence $1\le r\le d\le N$.

If $r=1$, every $D_{\mathfrak n}$ with $\mathfrak n\in\MaxSpec D$ is
a DVR, so $D$ is Dedekind. By Theorem~\ref{prop:ring-classification-literature}
and Proposition~\ref{prop:dedekind-module-ranks},
\[
 d=\begin{cases}
 2,&r=1\text{ and }D\text{ is not a PID},\\
 r,&\text{otherwise}.
 \end{cases}
\]

For $R=\mathbb Z$, the orders in $L$ are the unital subrings
$D\subseteq\mathcal O_L$ with $m\coloneq[\mathcal O_L:D]<\aleph_0$
\cite[2.2]{Stevenhagen2008}. Indeed, $m\mathcal O_L\subseteq D\subseteq\mathcal O_L\cong\mathbb Z^N$
as abelian groups. Hence $\mu_{\mathbb Z}(D)\le N$ and
$\mathbb QD=\mathbb Q\mathcal O_L=L$.
For a field $k$, a $k[t]$-order $D$ gives a finite morphism $\Spec D\to\mathbb A^1_k$
from an integral affine curve. Conversely, Noether normalization
\cite[13.3]{Eisenbud} makes the coordinate ring $D$ of any such curve
finite over $k[t]$ for a suitable $t$. Since the $k(t)$-algebra
$k(t)D$ is a finite-dimensional domain, $k(t)D=\Frac(D)$.

\begin{proposition}\label{prop:order-discriminant-layer}
Suppose $L/F$ is separable. Choose an $R$-basis $w_1,\ldots,w_N$
of $D$ with discriminant
$\Delta\coloneq\det\bigl(\operatorname{Tr}_{L/F}(w_iw_j)\bigr)_{1\le i,j\le N}$
\cite[pp.~225--226]{Stevenhagen2008}.
Set $B\coloneq D/\Delta^N D$, $H\coloneq\sqrt{0_B}$,
$S\coloneq B/H$ and $W\coloneq H^{N-1}/H^N$.
Then $\Delta\ne0$ and for $\mathfrak n\in\MaxSpec D$,
\[
 \musp[\mathfrak n]{D}=
 \begin{cases}
  1,&\Delta\notin\mathfrak n,\\
  \dim_{D/\mathfrak n}(W\otimes_S D/\mathfrak n),&\Delta\in\mathfrak n.
 \end{cases}
\]
We have $r=\max\{1,\mu_S(W)\}$, with $W\ne0$ and $r=\mu_S(W)$
if $\Delta\notin R^\times$.
\end{proposition}
\begin{proof}
For $z\in D$, the matrix of multiplication by $z$ in the basis
$(w_i)$ lies in $\operatorname{M}_N(R)$, so $\operatorname{Tr}_{L/F}(z)\in R$.
By \cite[I.3.1(c),(d)]{Milne1980}, a finite commutative algebra over
a field has nonzero discriminant precisely when it is a product of
finite separable field extensions. Applied to $L/F$, this gives
$\Delta\in R\setminus\{0\}$.

Fix $\mathfrak n\in\MaxSpec D$ and put $A\coloneq D_{\mathfrak n}$,
$\mathfrak p\coloneq\mathfrak n A$. By \cite[5.8]{AtiyahMacdonald},
$\mathfrak n\cap R=\pi R$ for some prime element $\pi$.
In the basis $(w_i+\pi D)$ of $D/\pi D$ over $R/\pi R$,
the multiplication matrices are the reductions modulo $\pi$ of
those over $R$. Hence the discriminant of this basis is $\Delta+\pi R$.

If $\Delta\notin\mathfrak n$, then $\Delta+\pi R\ne0$.
By the same criterion, $D/\pi D$
is a product of fields, so $A/\pi A\cong(D/\pi D)_{\mathfrak n/\pi D}$
is a field. Thus $\mathfrak p=\pi A$, and $A$ is a DVR by
\cite[9.2]{AtiyahMacdonald}. Hence $\musp[\mathfrak n]{D}=1$.

Suppose $\Delta\in\mathfrak n$ and put $J\coloneq\Delta^N A$.
Since $\dim A=1$ and $0\ne J\subseteq\mathfrak p^N$,
$\sqrt J=\mathfrak p$. Thus $B_{\mathfrak n}=A/J$,
$H_{\mathfrak n}=\mathfrak p/J$, $S_{\mathfrak n}=A/\mathfrak p$ and
\begin{equation}\label{eq:order-layer}
 W\otimes_S D/\mathfrak n\cong W_{\mathfrak n}
 \cong (\mathfrak p^{N-1}/J)/(\mathfrak p^N/J)
 \cong \mathfrak p^{N-1}/\mathfrak p^N.
\end{equation}
By Proposition~\ref{prop:ikeda-computation},
$e_{\mathfrak p}(A)=\musp[\mathfrak n]{D}\le N$.
Hence Lemma~\ref{lem:hilbert-bounds} gives
\[
 e_{\mathfrak p}(A)=\min\{N,e_{\mathfrak p}(A)\}
 \le H_A(N-1)=\dim_{D/\mathfrak n}(W\otimes_S D/\mathfrak n)
 \le e_{\mathfrak p}(A).
\]

If $\Delta\in R^\times$, then $S=0$, $W=0$ and $r=1$.
Otherwise $D/\Delta D\cong(R/\Delta R)^N\ne0$, so
$V_{\max}(\Delta D)\ne\varnothing$. Since $S$ is reduced Artinian,
\cite[8.7]{AtiyahMacdonald} gives
$S\cong\prod_{\mathfrak n\in V_{\max}(\Delta D)}D/\mathfrak n$.
Since $\musp[\mathfrak n]{D}\ge\mu_{\mathfrak n}(D)=1$ for
$\mathfrak n\in V_{\max}(\Delta D)$, Proposition~\ref{prop:product-special-ranks}
gives
\[
 \mu_S(W)=\max_{\mathfrak n\in V_{\max}(\Delta D)}
 \dim_{D/\mathfrak n}(W\otimes_S D/\mathfrak n)
 =\max_{\mathfrak n\in V_{\max}(\Delta D)}\musp[\mathfrak n]{D}=r\ge1.\qedhere
\]
\end{proof}

\begin{remark}\label{rem:order-discriminant-index}
For $R=\mathbb Z$, one can compute $\Delta$ in
Proposition~\ref{prop:order-discriminant-layer} from the field discriminant
by $\Delta=[\mathcal O_L:D]^2\operatorname{disc}(\mathcal O_L)$
\cite[(7-3)]{Stevenhagen2008}.
\end{remark}

For a number field $L$, write $h_L\coloneq|\operatorname{Cl}(\mathcal O_L)|$
for its ordinary ideal class number \cite[(4-1)]{Stevenhagen2008}.

\begin{proposition}\label{prop:quadratic-radical-orders}
Take $R=\mathbb Z$. For a nonsquare integer $a$, set
$L\coloneq\mathbb Q(\sqrt a)$ and
$D\coloneq\mathbb Z[\sqrt a]$. Then
\[
 (r,d)=
 \begin{cases}
 (2,2),&\text{if $p^2\mid a$ for some prime $p$ or $a\equiv1\pmod4$,}\\
 (1,1),&\text{if $a$ is squarefree, $a\equiv2,3\pmod4$, and $h_L=1$,}\\
 (1,2),&\text{if $a$ is squarefree, $a\equiv2,3\pmod4$, and $h_L>1$.}
 \end{cases}
\]
For $a<0$, $d=1$ precisely when $a\in\{-1,-2\}$.
\end{proposition}
\begin{proof}
Put $t\coloneq\sqrt a$. In the basis $1,t$ of $D$,
$\Delta=\det\bigl(\operatorname{diag}(2,2a)\bigr)=4a$.
Here $1\le r\le d\le2$, and Proposition~\ref{prop:order-discriminant-layer}
gives $\musp[\mathfrak n]{D}=1$ for $2a\notin\mathfrak n$.

Fix a prime $p\mid2a$. Put
\[
 c\coloneq\begin{cases}0,&p\mid a,\\1,&p=2,\ 2\nmid a,\end{cases}
 \qquad y\coloneq t-c.
\]
Since $p\mid2c$ and $p\mid a-c^2$,
we have $y^2=a-c^2-2cy\in pD$. Thus $\mathbb F_p[Y]/(Y^2)\cong D/pD$
via $Y\mapsto y+pD$. Hence $V_{\max}(pD)=\{\mathfrak n\}$,
where $\mathfrak n\coloneq(p,y)$ and $D/\mathfrak n\cong\mathbb F_p$.
Put $g\coloneq\gcd(p^2,a-c^2)$. In the basis $1,y$ we have
$\mathfrak n=p\mathbb Z\oplus\mathbb Zy$ and
$\mathfrak n^2=p^2\mathbb Z+p\mathbb Zy+\mathbb Zy^2
=g\mathbb Z\oplus p\mathbb Zy$.
Hence $\mathfrak n/\mathfrak n^2\cong(p\mathbb Z/g\mathbb Z)\oplus\mathbb F_p$.
Since $\mathfrak n/\mathfrak n^2$ is a $D/\mathfrak n$-vector space,
$(\mathfrak n/\mathfrak n^2)_{\mathfrak n}\cong\mathfrak n/\mathfrak n^2$.
Thus Proposition~\ref{prop:order-discriminant-layer} and
\eqref{eq:order-layer} with $N=2$ give
\[
 \musp[\mathfrak n]{D}
 =\dim_{\mathbb F_p}(\mathfrak n/\mathfrak n^2)
 =\begin{cases}
  2,&p^2\mid a-c^2,\\
  1,&p^2\nmid a-c^2.
 \end{cases}
\]
For $p\ne2$ we have $c=0$, so $p^2\mid a-c^2$ means $p^2\mid a$. For $p=2$, the condition
$4\mid a-c^2$ is equivalent to $a\equiv0,1\pmod4$.
Thus $r=d=2$ if $p^2\mid a$ for some prime $p$ or $a\equiv1\pmod4$.
Otherwise $r=1$ and $D$ is Dedekind. Thus $D=\overline D$, and integrality of $\mathbb Z\subseteq D$ gives
$\overline D=\mathcal O_L$. Hence $d=1$ precisely
when $D$ is a PID, that is, when $h_L=1$.

Suppose $a<0$. If $r=2$, then $d=2$ and $a\notin\{-1,-2\}$.
If $r=1$, then $\mathcal O_L=D=\mathbb Z\oplus\mathbb Zt$,
so $\operatorname{disc}(\mathcal O_L)=\Delta=4a$.
By \cite[Theorem, p.~2, and \S~6]{Stark1967}, $h_L=1$ precisely for
$4a\in\{-4,-8\}$, that is, for $a\in\{-1,-2\}$.
\end{proof}

\begin{remark}\label{rem:orders-and-curves}\leavevmode
\begin{enumerate}[label=\textup{(\roman*)}]
\item\label{rem:quadratic-continued-fractions}
In the notation of Proposition~\ref{prop:quadratic-radical-orders},
suppose $a>0$ is squarefree and $a\equiv2,3\pmod4$.
The continued fraction criterion for $h_L=1$ in
\cite[2.8(1),(4)]{LouboutinMollinWilliams1992} then determines $d$.
\item\label{rem:affine-curve-computation}
Let $k$ be a perfect field and
$D\coloneq k[x_1,\ldots,x_n]/(f_1,\ldots,f_s)$ a domain with $\dim D=1$.
Let $J$ be the ideal of $D$ generated by the $(n-1)$-minors of
$(\partial f_i/\partial x_j)_{i,j}$.
By the Jacobian criterion \cite[16.19, 16.20]{Eisenbud},
$\Sigma\coloneq V(J)$ is the set of singular points of $\Spec D$.
Since $(0)\notin\Sigma$, we have $J\ne0$,
$\Sigma=V_{\max}(J)$ and $|\Sigma|<\aleph_0$.
For $\mathfrak m\in\MaxSpec D\setminus\Sigma$, $D_{\mathfrak m}$ is a DVR.
For $\mathfrak m\in\Sigma$,
$\musp[\mathfrak m]{D}\ge\dim_{D/\mathfrak m}(\mathfrak m/\mathfrak m^2)\ge2$.
Thus Proposition~\ref{prop:ikeda-computation} gives
\[
 \muloc[D]{D}=\max\Bigl(\{1\}\cup
 \bigl\{e_{\mathfrak mD_{\mathfrak m}}(D_{\mathfrak m})\mid
       \mathfrak m\in\Sigma\bigr\}\Bigr).
\]
If $\Sigma\ne\varnothing$, Theorem~\ref{prop:ring-classification-literature}
gives $\musp[D]{D}=\muloc[D]{D}\ge2$.
Otherwise $D$ is Dedekind and Proposition~\ref{prop:dedekind-module-ranks}
gives $\musp[D]{D}=1$ for a PID and $2$ otherwise.
\end{enumerate}
\end{remark}

\begin{proposition}\label{prop:order-inseparable-bound}
Let $E$ be the maximal separable subextension of $L/F$ and let $q\coloneq[L:E]$ be the
inseparable degree of $L/F$.
Choose $\alpha\in D$ with $E=F(\alpha)$ and let $f$ be its monic minimal
polynomial over $F$. Then $c\coloneq\operatorname{disc}(f)\in R\setminus\{0\}$
and $\musp[\mathfrak n]{D}\le q$ for every
$\mathfrak n\in\MaxSpec D\setminus V_{\max}(cD)$.
\end{proposition}
\begin{proof}
By the primitive element theorem \cite[V, \S~7, Theorem~1]{BourbakiAlgebraII},
write $E=F(\beta)$. Since $L=(R\setminus\{0\})^{-1}D$, we may take
$\alpha\coloneq s\beta\in D$ for some $0\ne s\in R$ with $F(\alpha)=E$.
Since $R$ is integrally closed and $\alpha$
is integral over $R$, we have $f\in R[T]$ by \cite[14.14]{AltmanKleiman}.
Set $A\coloneq R[\alpha]\cong R[T]/(f)$. By
\cite[IV, \S~6, definition~2]{BourbakiAlgebraII},
$c=\operatorname{disc}(1,\alpha,\ldots,\alpha^{\deg f-1})$.
Applying Proposition~\ref{prop:order-discriminant-layer} to the $R$-order
$A$ in the separable extension $E/F$ gives $c\ne0$ and
$\musp[\mathfrak p]{A}=1$ for $\mathfrak p\in\MaxSpec A\setminus V_{\max}(cA)$.
For $\mathfrak n\in\MaxSpec D\setminus V_{\max}(cD)$,
$\mathfrak p\coloneq\mathfrak n\cap A$ is maximal by integrality
and $c\notin\mathfrak p$, so $A_{\mathfrak p}$ is a DVR.

Put $D'\coloneq(A\setminus\mathfrak p)^{-1}D$.
Then $\mu_{A_{\mathfrak p}}(D')\le\mu_A(D)\le\mu_R(D)<\aleph_0$.
As $D'\subseteq L$ and $F\otimes_R D\cong L$, we have
$E\otimes_{A_{\mathfrak p}}D'\cong L$. Thus $D'$ is torsion-free
over the DVR $A_{\mathfrak p}$ and $D'\cong A_{\mathfrak p}^q$
as $A_{\mathfrak p}$-modules.
For each ideal $I\subseteq D'$, Proposition~\ref{prop:pid-generator-monotonicity}
gives $\mu_{D'}(I)\le\mu_{A_{\mathfrak p}}(I)\le q$.
Since $D_{\mathfrak n}\cong D'_{\mathfrak nD'}$,
Remark~\ref{prop:special-rank-basic}\ref{prop:special-rank-localization}
gives $\musp[\mathfrak n]{D}=\musp[\mathfrak nD']{D'}\le\musp[D']{D'}\le q$.
\end{proof}

\begin{corollary}\label{cor:order-separable-maximizers}
In the notation of Proposition~\ref{prop:order-inseparable-bound}, put
$Z\coloneq\{\mathfrak n\in\MaxSpec D\mid\musp[\mathfrak n]{D}=d\}$.
Then $|V_{\max}(cD)|<\aleph_0$, and $Z\subseteq V_{\max}(cD)$ if $d>q$.
\end{corollary}
\begin{proof}
We have $|V_{\max}(cD)|<\aleph_0$ since $\dim D=1$ and $c\ne0$.
For $d>q$ and $\mathfrak n\in Z$, Proposition~\ref{prop:order-inseparable-bound}
gives $c\in\mathfrak n$ since $\musp[\mathfrak n]{D}=d>q$.
\end{proof}

\subsection{Prescribed local numbers and computability}\label{subsec:prescribed}

\begin{proposition}\label{ex:prescribed-local-dilworth}
Let $k$ be a field and $(r_i)_{i\ge1}$ a sequence of integers with $r_i\ge2$.
There is a Noetherian $k$-domain $D$ with $\dim D=1$ and
$\MaxSpec D=\{\mathfrak m_i\mid i\ge1\}$ such that
\[
  \musp[\mathfrak m_i]{D}=r_i,\qquad
  \musp[D]{D}=\muloc[D]{D}=\sup_{i\ge1}r_i.
\]
\end{proposition}
\begin{proof}
For independent indeterminates $t_i$, put
\[
 A_i\coloneq k[t_i^{r_i},\ldots,t_i^{2r_i-1}],\qquad
 \mathfrak q_i\coloneq(t_i^{r_i},\ldots,t_i^{2r_i-1})A_i.
\]
Take tensor products over $k$, with the convention of
\cite[III, \S~4, Definition~5]{BourbakiAlgebraI}. Set
\[
 A\coloneq\bigotimes_{i\ge1}A_i
 =\varinjlim_{\substack{J\subseteq\mathbb Z_{>0}\\ |J|<\aleph_0}}
   \bigotimes_{i\in J}A_i,
 \qquad D\coloneq\left(A\setminus\bigcup_{i\ge1}\mathfrak q_i A\right)^{-1}A,
 \qquad \mathfrak m_i\coloneq\mathfrak q_iD,
\]
where the transition maps insert units in the additional factors.
By \cite[Proposition~1]{Hochster1973}, $D$ is a Noetherian
domain with the stated maximal ideals. For each $i$ there is a
field extension $K_i/k$ such that
$D_{\mathfrak m_i}\cong(B_i)_{\mathfrak n_i}$, where
\[
 B_i\coloneq K_i\otimes_k A_i
 \cong K_i[t_i^{r_i},\ldots,t_i^{2r_i-1}]
 =K_i+t_i^{r_i}K_i[t_i],\qquad
 \mathfrak n_i\coloneq\mathfrak q_iB_i=t_i^{r_i}K_i[t_i].
\]
Since $K_i[t_i]$ is integral over $B_i$,
$\dim B_i=1$ and $\dim D_{\mathfrak m_i}=1$ for every $i$.
Hence $\dim D=1$.

For the primitive numerical semigroup
$\langle r_i,\ldots,2r_i-1\rangle=\{0\}\cup\mathbb Z_{\ge r_i}$,
\cite[24(1),(2)]{Pettersson1999} gives
$(B_i:\overline{B_i})=\mathfrak n_i$ and $\musp[B_i]{B_i}=r_i$.
Since $t_i^{r_i}\in B_i$ and $t_i=t_i^{r_i+1}/t_i^{r_i}$,
$t_i\in\overline{B_i}\setminus B_i$. As
$V_{\max}((B_i:\overline{B_i}))=\{\mathfrak n_i\}$,
Proposition~\ref{prop:conductor-witness} gives
$\musp[\mathfrak m_i]{D}=\musp[\mathfrak n_i]{B_i}=r_i\ge2$.
Thus $D$ is not Dedekind and Theorem~\ref{prop:ring-classification-literature}
gives $\musp[D]{D}=\muloc[D]{D}=\sup_{i\ge1}r_i$.
\end{proof}

\begin{remark}\label{rem:hochster-example}
Proposition~\ref{ex:prescribed-local-dilworth} generalizes Hochster's
example \cite[Example~1]{Hochster1973}, which corresponds to $r_i=2$, $i\ge1$.
\end{remark}

\begin{proposition}\label{ex:noncomputable-dilworth}
Let $T$ be a one-tape Turing machine \cite[7.1]{Barak2020}.
Number the steps of its computation on input $0$ starting at $1$.
For each $i\ge1$, put
\[
 r_i\coloneq
 \begin{cases}
  4,&\text{if $T$ halts at step $i$},\\
  3,&\text{otherwise}.
 \end{cases}
\]
For any fixed field $k$, let $D_T$ be the $k$-domain constructed in
Proposition~\ref{ex:prescribed-local-dilworth} for this sequence.
Then the function $T\mapsto\musp[D_T]{D_T}$ is uncomputable in the sense
of \cite[7.2]{Barak2020}. So is every function assigning to $T$ a finite
list containing an index $i$ with $\musp[\mathfrak m_i]{D_T}=\musp[D_T]{D_T}$.
\end{proposition}
\begin{proof}
By Proposition~\ref{ex:prescribed-local-dilworth},
\[
 \musp[D_T]{D_T}=\sup_{i\ge1}r_i=
 \begin{cases}
 4,&\text{if $T$ halts on input $0$},\\
 3,&\text{otherwise}.
 \end{cases}
\]
For any such list $i_1,\ldots,i_s$,
$\musp[D_T]{D_T}=\max_{1\le j\le s}r_{i_j}$.
Simulating $T$ for at most $\max_j i_j$ steps determines this maximum.
Either computation would decide the fixed-input halting problem,
contrary to \cite[9.9]{Barak2020}.
\end{proof}

\section*{Acknowledgements}
This work was performed at the Saint Petersburg Leonhard Euler
International Mathematical Institute and supported by the Ministry of
Science and Higher Education of the Russian Federation
(agreement no.~075-15-2025-343).

\section*{Declaration of generative AI use}
The author used generative AI to review the literature, develop the
results, construct and check proofs, and write the manuscript.
The author used it to help choose research directions for
Section~\ref{sec:applications} and Subsection~\ref{subsec:orders}.


\begin{thebibliography}{99}
\bibitem{Cohen1950}
I.~S.~Cohen, \emph{Commutative rings with restricted minimum condition},
Duke Math. J. \textbf{17} (1950), no.~1, 27--42.
\href{https://doi.org/10.1215/S0012-7094-50-01704-2}{doi:10.1215/S0012-7094-50-01704-2}.

\bibitem{Matsumura1990}
H.~Matsumura, \emph{Some new results on numbers of generators of ideals
in local rings}, in \emph{Topics in Algebra, Part 2} (Warsaw, 1988),
Banach Center Publ., vol.~26, part~2, PWN, Warsaw, 1990, 157--161.
\href{https://doi.org/10.4064/-26-2-157-161}{doi:10.4064/-26-2-157-161}.

\bibitem{Sekiguchi1996}
H.~Sekiguchi, \emph{The upper bound of the Dilworth number and the Rees
number of Noetherian local rings with a Hilbert function},
Adv. Math. \textbf{124} (1996), no.~2, 197--206.
\href{https://doi.org/10.1006/aima.1996.0082}{doi:10.1006/aima.1996.0082}.

\bibitem{HassaniEtAl2000}
S.~Ameziane Hassani, S.-E.~Kabbaj, J.~S.~Okon, and J.~P.~Vicknair,
\emph{The Dilworth number of group rings over an Artin local ring},
Commun. Algebra \textbf{28} (2000), no.~10, 4597--4609.
\href{https://doi.org/10.1080/00927870008827106}{doi:10.1080/00927870008827106}.

\bibitem{IkedaWatanabe2009}
H.~Ikeda and J.~Watanabe, \emph{The Dilworth lattice of Artinian rings},
J. Commut. Algebra \textbf{1} (2009), no.~2, 315--326.
\href{https://doi.org/10.1216/JCA-2009-1-2-315}{doi:10.1216/JCA-2009-1-2-315}.

\bibitem{Asgharzadeh}
M.~Asgharzadeh, \emph{On the Rees, Dilworth and Matsumura number},
preprint, 2017, revised 2026.
\href{https://arxiv.org/abs/1712.03828v3}{arXiv:1712.03828v3}.

\bibitem{AltmanKleiman}
A.~B.~Altman and S.~L.~Kleiman, \emph{A Term of Commutative Algebra},
Worldwide Center of Mathematics, Cambridge, MA, 2013, version of April~11, 2021.
\href{https://dspace.mit.edu/handle/1721.1/116075.2}{MIT DSpace}.

\bibitem{BourbakiSets}
N.~Bourbaki, \emph{Theory of Sets}, Elements of Mathematics,
Springer, Berlin--Heidelberg, 2004.
\href{https://doi.org/10.1007/978-3-642-59309-3}{doi:10.1007/978-3-642-59309-3}.

\bibitem{AtiyahMacdonald}
M.~F.~Atiyah and I.~G.~Macdonald,
\emph{Introduction to Commutative Algebra}, Addison--Wesley, Reading, MA, 1969.
\href{https://doi.org/10.1201/9780429493638}{doi:10.1201/9780429493638}.
Russian translation, Mir, Moscow, 1972.

\bibitem{Forster1964}
O.~Forster, \emph{\"Uber die Anzahl der Erzeugenden eines Ideals in einem
Noetherschen Ring}, Math. Z. \textbf{84} (1964), no.~1, 80--87.
\href{https://doi.org/10.1007/BF01112211}{doi:10.1007/BF01112211}.

\bibitem{Kudryakov2026}
D.~Kudryakov, \emph{Noetherian rings of non-local rank},
Commun. Algebra \textbf{54} (2026), no.~5, 2140--2144.
\href{https://doi.org/10.1080/00927872.2025.2575845}{doi:10.1080/00927872.2025.2575845}.

\bibitem{IschebeckRao}
F.~Ischebeck and R.~A.~Rao,
\emph{Ideals and Reality: Projective Modules and Number of Generators
of Ideals}, Springer Monographs in Mathematics, Springer, Berlin--Heidelberg, 2005.
\href{https://doi.org/10.1007/b137484}{doi:10.1007/b137484}.

\bibitem{Eisenbud}
D.~Eisenbud, \emph{Commutative Algebra with a View Toward Algebraic Geometry},
Graduate Texts in Mathematics, vol.~150, Springer, New York, 1995.
\href{https://doi.org/10.1007/978-1-4612-5350-1}{doi:10.1007/978-1-4612-5350-1}.

\bibitem{Matsumura}
H.~Matsumura, \emph{Commutative Ring Theory}, corrected paperback edition,
Cambridge Studies in Advanced Mathematics, vol.~8,
Cambridge University Press, Cambridge, 1989.
\href{https://doi.org/10.1017/CBO9781139171762}{doi:10.1017/CBO9781139171762}.

\bibitem{Gilmer1972}
R.~Gilmer, \emph{On commutative rings of finite rank},
Duke Math. J. \textbf{39} (1972), no.~2, 381--383.
\href{https://doi.org/10.1215/S0012-7094-72-03945-2}{doi:10.1215/S0012-7094-72-03945-2}.

\bibitem{WiegandWiegand1975}
R.~Wiegand and S.~Wiegand, \emph{Finitely generated modules over Bezout rings},
Pacific J. Math. \textbf{58} (1975), no.~2, 655--664.
\href{https://doi.org/10.2140/pjm.1975.58.655}{doi:10.2140/pjm.1975.58.655}.

\bibitem{Clark2018}
P.~L.~Clark, \emph{A note on rings of finite rank},
Commun. Algebra \textbf{46} (2018), no.~10, 4223--4232.
\href{https://doi.org/10.1080/00927872.2017.1392540}{doi:10.1080/00927872.2017.1392540}.

\bibitem{Gunston1998}
T.~K.~Gunston, \emph{Cohomological degrees, Dilworth numbers and linear
resolution}, Ph.D. thesis, Rutgers University, New Brunswick, NJ, 1998.
\href{https://arxiv.org/abs/1008.3711}{arXiv:1008.3711}.

\bibitem{BrunsHerzog1998}
W.~Bruns and J.~Herzog,
\emph{Cohen--Macaulay Rings}, revised edition, Cambridge Studies in
Advanced Mathematics, vol.~39, Cambridge University Press, Cambridge, 1998.
\href{https://doi.org/10.1017/CBO9780511608681}{doi:10.1017/CBO9780511608681}.

\bibitem{BovdiKurdachenko2021}
V.~A.~Bovdi and L.~A.~Kurdachenko,
\emph{Some ranks of modules over group rings},
Commun. Algebra \textbf{49} (2021), no.~3, 1225--1234.
\href{https://doi.org/10.1080/00927872.2020.1831007}{doi:10.1080/00927872.2020.1831007}.

\bibitem{Ikeda1996}
H.~Ikeda, \emph{Results on Dilworth and Rees numbers of Artinian local rings},
Japan. J. Math. (N.S.) \textbf{22} (1996), no.~1, 147--158.
\href{https://doi.org/10.4099/math1924.22.147}{doi:10.4099/math1924.22.147}.

\bibitem{OkonVicknair2000}
J.~S.~Okon and J.~P.~Vicknair,
\emph{A Gorenstein ring with larger Dilworth number than Sperner number},
Canad. Math. Bull. \textbf{43} (2000), no.~1, 100--104.
\href{https://doi.org/10.4153/CMB-2000-015-2}{doi:10.4153/CMB-2000-015-2}.

\bibitem{Zanardo2015}
P.~Zanardo, \emph{The Mal'cev rank for modules over pseudo-valuation domains},
Commun. Algebra \textbf{43} (2015), no.~1, 158--173.
\href{https://doi.org/10.1080/00927872.2014.897553}{doi:10.1080/00927872.2014.897553}.

\bibitem{Ikeda1997}
H.~Ikeda, \emph{The Dilworth number and Rees number of one-dimensional modules},
Commun. Algebra \textbf{25} (1997), no.~8, 2627--2633.
\href{https://doi.org/10.1080/00927879708826011}{doi:10.1080/00927879708826011}.

\bibitem{OkonRushVicknair2000}
J.~S.~Okon, D.~E.~Rush, and J.~P.~Vicknair,
\emph{Numbers of generators of ideals in a group ring of an elementary
abelian $p$-group}, J. Algebra \textbf{224} (2000), no.~1, 1--22.
\href{https://doi.org/10.1006/jabr.1999.8082}{doi:10.1006/jabr.1999.8082}.

\bibitem{Levy1966}
L.~S.~Levy, \emph{Decomposing pairs of modules},
Trans. Amer. Math. Soc. \textbf{122} (1966), no.~1, 64--80.
\href{https://doi.org/10.1090/S0002-9947-1966-0194467-9}{doi:10.1090/S0002-9947-1966-0194467-9}.

\bibitem{Swan1967}
R.~G.~Swan, \emph{The number of generators of a module},
Math. Z. \textbf{102} (1967), no.~4, 318--322.
\href{https://doi.org/10.1007/BF01110912}{doi:10.1007/BF01110912}.

\bibitem{Sally1978}
J.~D.~Sally, \emph{Numbers of Generators of Ideals in Local Rings},
Lecture Notes in Pure and Applied Mathematics, vol.~35,
Marcel Dekker, New York--Basel, 1978.

\bibitem{Kirby1975}
D.~Kirby, \emph{The reduction number of a one-dimensional local ring},
J. London Math. Soc. (2) \textbf{10} (1975), no.~4, 471--481.
\href{https://doi.org/10.1112/jlms/s2-10.4.471}{doi:10.1112/jlms/s2-10.4.471}.

\bibitem{Mehdi2013}
A.~R.~Mehdi, \emph{Purity relative to classes of finitely presented modules},
J. Algebra Appl. \textbf{12} (2013), no.~8, 1350050.
\href{https://doi.org/10.1142/S0219498813500503}{doi:10.1142/S0219498813500503}.

\bibitem{AlKawaritCouchot2011}
W.~Al-Kawarit and F.~Couchot,
\emph{Comparison of some purities, flatnesses and injectivities},
Commun. Algebra \textbf{39} (2011), no.~10, 3879--3896.
\href{https://doi.org/10.1080/00927872.2010.514315}{doi:10.1080/00927872.2010.514315}.

\bibitem{ZhuChenZhang2003}
Z.~Zhu, J.~Chen, and X.~Zhang, \emph{On $(m,n)$-purity of modules},
East-West J. Math. \textbf{5} (2003), no.~1, 35--44.
\href{https://www.researchgate.net/publication/266716895_On_mn-purity_of_modules}{Author's copy}.

\bibitem{Guyot2022}
L.~Guyot, \emph{Equivalent generating vectors of finitely generated
modules over commutative rings},
J. Pure Appl. Algebra \textbf{226} (2022), no.~6, 106963.
\href{https://doi.org/10.1016/j.jpaa.2021.106963}{doi:10.1016/j.jpaa.2021.106963}.

\bibitem{DoughertyKimKulosman2009}
S.~T.~Dougherty, J.-L.~Kim, and H.~Kulosman,
\emph{MDS codes over finite principal ideal rings},
Des. Codes Cryptogr. \textbf{50} (2009), no.~1, 77--92.
\href{https://doi.org/10.1007/s10623-008-9215-5}{doi:10.1007/s10623-008-9215-5}.

\bibitem{Lam2006}
T.~Y.~Lam, \emph{Serre's Problem on Projective Modules},
Springer Monographs in Mathematics, Springer, Berlin--Heidelberg, 2006.
\href{https://doi.org/10.1007/978-3-540-34575-6}{doi:10.1007/978-3-540-34575-6}.

\bibitem{Swan1962}
R.~G.~Swan, \emph{Vector bundles and projective modules},
Trans. Amer. Math. Soc. \textbf{105} (1962), no.~2, 264--277.
\href{https://doi.org/10.1090/S0002-9947-1962-0143225-6}{doi:10.1090/S0002-9947-1962-0143225-6}.

\bibitem{AndersonFuller1992}
F.~W.~Anderson and K.~R.~Fuller,
\emph{Rings and Categories of Modules}, second edition,
Graduate Texts in Mathematics, vol.~13, Springer-Verlag, New York, 1992.
\href{https://doi.org/10.1007/978-1-4612-4418-9}{doi:10.1007/978-1-4612-4418-9}.

\bibitem{Weibel2013}
C.~A.~Weibel, \emph{The $K$-book: An Introduction to Algebraic $K$-theory},
Graduate Studies in Mathematics, vol.~145, American Mathematical Society,
Providence, RI, 2013.
\href{https://doi.org/10.1090/gsm/145}{doi:10.1090/gsm/145}.

\bibitem{Watanabe1987}
J.~Watanabe, \emph{The Dilworth number of Artinian rings and finite posets
with rank function}, in M.~Nagata and H.~Matsumura (eds.),
\emph{Commutative Algebra and Combinatorics},
Adv. Stud. Pure Math., vol.~11, Kinokuniya, Tokyo, and North-Holland,
Amsterdam, 1987, 303--312.
\href{https://doi.org/10.2969/aspm/01110303}{doi:10.2969/aspm/01110303}.

\bibitem{Hochster1973}
M.~Hochster, \emph{Non-openness of loci in Noetherian rings},
Duke Math. J. \textbf{40} (1973), no.~1, 215--219.
\href{https://doi.org/10.1215/S0012-7094-73-04020-9}{doi:10.1215/S0012-7094-73-04020-9}.

\bibitem{Barak2020}
B.~Barak, \emph{Introduction to Theoretical Computer Science},
textbook manuscript, August 2020.
\href{https://github.com/boazbk/tcs/releases/tag/0.9}{Version~0.9}.

\bibitem{Pettersson1999}
K.~Pettersson, \emph{Strong $n$-generators and the rank of some Noetherian one-dimensional integral domains},
Math. Scand. \textbf{85} (1999), no.~2, 184--194.
\href{https://doi.org/10.7146/math.scand.a-18271}{doi:10.7146/math.scand.a-18271}.

\bibitem{Rossi2011}
M.~E.~Rossi, \emph{Hilbert functions of Cohen--Macaulay local rings},
in \emph{Commutative Algebra and Its Connections to Geometry},
Contemp. Math., vol.~555, American Mathematical Society, Providence, RI,
2011, 173--200.
\href{https://doi.org/10.1090/conm/555/10997}{doi:10.1090/conm/555/10997}.

\bibitem{Milne1980}
J.~S.~Milne, \emph{\'Etale Cohomology}, Princeton Mathematical Series,
vol.~33, Princeton University Press, Princeton, NJ, 1980.
\href{https://doi.org/10.1515/9781400883981}{doi:10.1515/9781400883981}.

\bibitem{Stark1967}
H.~M.~Stark, \emph{A complete determination of the complex quadratic
fields of class-number one}, Michigan Math. J. \textbf{14} (1967),
no.~1, 1--27.
\href{https://doi.org/10.1307/mmj/1028999653}{doi:10.1307/mmj/1028999653}.

\bibitem{LouboutinMollinWilliams1992}
S.~Louboutin, R.~A.~Mollin, and H.~C.~Williams,
\emph{Class numbers of real quadratic fields, continued fractions, reduced
ideals, prime-producing quadratic polynomials and quadratic residue covers},
Canad. J. Math. \textbf{44} (1992), no.~4, 824--842.
\href{https://doi.org/10.4153/CJM-1992-049-0}{doi:10.4153/CJM-1992-049-0}.

\bibitem{Voight2021}
J.~Voight, \emph{Quaternion Algebras}, Graduate Texts in Mathematics,
vol.~288, Springer, Cham, 2021.
\href{https://doi.org/10.1007/978-3-030-56694-4}{doi:10.1007/978-3-030-56694-4}.

\bibitem{BourbakiAlgebraI}
N.~Bourbaki, \emph{Algebra I: Chapters 1--3}, Elements of Mathematics,
Hermann, Paris, and Addison--Wesley, Reading, MA, 1974.
\href{https://books.google.com/books/about/Algebra_I.html?id=a1Gkn31jcV0C}{Google Books}.

\bibitem{GreuelLaplagneSeelisch2010}
G.-M.~Greuel, S.~Laplagne, and F.~Seelisch,
\emph{Normalization of rings},
J. Symbolic Comput. \textbf{45} (2010), no.~9, 887--901.
\href{https://doi.org/10.1016/j.jsc.2010.04.002}{doi:10.1016/j.jsc.2010.04.002}.

\bibitem{Stevenhagen2008}
P.~Stevenhagen, \emph{The arithmetic of number rings},
in J.~P.~Buhler and P.~Stevenhagen (eds.),
\emph{Algorithmic Number Theory: Lattices, Number Fields, Curves and Cryptography},
MSRI Publ., vol.~44, Cambridge University Press, Cambridge, 2008, 209--266.
\href{https://doi.org/10.1017/9781139049801.009}{doi:10.1017/9781139049801.009}.

\bibitem{BourbakiAlgebraII}
N.~Bourbaki, \emph{Algebra II: Chapters 4--7}, Elements of Mathematics,
Springer, Berlin--Heidelberg, 2003.
\href{https://doi.org/10.1007/978-3-642-61698-3}{doi:10.1007/978-3-642-61698-3}.

\bibitem{Marseglia2024}
S.~Marseglia, \emph{Cohen--Macaulay type of orders, generators and ideal classes},
J. Algebra \textbf{658} (2024), 247--276.
\href{https://doi.org/10.1016/j.jalgebra.2024.05.051}{doi:10.1016/j.jalgebra.2024.05.051}.

\end{thebibliography}
\end{document}